\documentclass[12pt, reqno]{amsart}
\usepackage{amsmath, amsthm, amscd, amsfonts, amssymb, graphicx, xcolor}
\usepackage{tikz}
\usetikzlibrary{arrows.meta, decorations.markings}
\usepackage[bookmarksnumbered, colorlinks, plainpages]{hyperref}
\usepackage{tikz-cd}
\usepackage{enumitem}
\usepackage{bm}
\usepackage{float}

\newtheorem{theorem}{Theorem}[section]
\newtheorem{lemma}[theorem]{Lemma}
\newtheorem{proposition}[theorem]{Proposition}

\theoremstyle{definition}
\newtheorem{definition}[theorem]{Definition}

\theoremstyle{remark}
\newtheorem{remark}[theorem]{Remark}
\numberwithin{equation}{section}
\newtheorem{notation}{Notation}[section]
\newtheorem{construction}{Construction}[section]
\DeclareMathOperator{\Hom}{Hom}
\DeclareMathOperator{\im}{im}

\begin{document}

\setcounter{page}{1}

\centerline{}

\centerline{}


\title[]{Inverse limit and Chow quotient of point configurations in projective spaces are not isomorphic}

\author[]{ Mahyar Hasani$^1$, S. Mohammad Hadi Hedayatzadeh$^2$, Lutz Hille$^3$,  }

\address{$^{1}$ Department of Mathematics, IPM - Institute for Research in Fundamental Sciences, Tehran, Iran}
\email{\textcolor[rgb]{0.00,0.00,0.84}{mahyarhasani@ipm.ir}}

\address{$^{2}$ Department of Mathematics, IPM - Institute for Research in Fundamental Sciences, Tehran, Iran}
\email{\textcolor[rgb]{0.00,0.00,0.84}{hadi@ipm.ir}}

\address{$^{3}$ Department of Mathematics,University of Münster, Münster , GERMANY.}
\email{\textcolor[rgb]{0.00,0.00,0.84}{lutz.hille@uni-muenster.de}}

%
%

\begin{abstract}

Assume $U(m,t)$ classifies the point configurations in general position with $t$ points in $\mathbb{P}^{m-1}$. Various compactifications have been constructed for this space so far, one of the most important  is Kapranov’s Chow quotient, which is denoted by
 $X(m,t)$.
 On the other hand, one can define many compactifications for  $U(m,t)$ using Geometric Invariant Theory, called GIT quotients. Fortunately, there are only finitely many different GIT quotients and they form an inverse system, thus one can define their inverse limit
  $M(m,t)$.
  In this paper we study 
  $M(m,t)$
   and investigate its relation to $X(m,t)$.
    In particular, we define a stratification
 for  
 $M(3,t)$ 
 via matroid decompositions of the hypersimplex $\Delta(3,t)$. We also introduce a combinatorial criterion to determine when matroid polytopes intersect in a face-fitting manner. Furthermore, we show that
  $X(3,5)\cong M(3,5)$ 
  but unlike this case and m=2, they are not  isomorphic in general such as when $m=3$ , $t=9$.
\newline
\end{abstract} \maketitle

\tableofcontents


\section{Introduction}

The study of various compactifications of the moduli of points in projective spaces has a long history and has been approached in many ways. We are interested in two of these approaches, one  using Kapranov’s Chow quotient and the other via
the inverse limit.  In the
easiest case, where we have $t$ points on the projective line,  the inverse limit and the Chow quotient  coincide and are isomorphic to the well-known Grothendieck–Knudsen moduli
 space $\overline{M}_{0,t}$ \cite{BH}.
 However, the relationship between them becomes more complicated in higher dimensions.
Fix $m\geq 2$ and $t\geq m+1$.
\begin{definition}
	A point configuration with parameters $m,t$ is a tuple $(p_1,...,p_t)$ such that 
	$p_i\in \mathbb{P}^{m-1}$ for every $i=1,...,t$. We also assume that we have at least $m+1$ general points in this configuration.
\end{definition}

  Assume we have a configuration of $t$ points $(p_1,...,p_t)$ in the projective space $\mathbb{P}^{m-1}$ in  general position. Two point configurations $(p_1,...,p_t)$ and $(q_1,...,q_t)$ are said to be isomorphic if there is an automorphism of 
$\mathbb{P}^{m-1}$  that sends $p_i$ to $q_i$ for all $i=1,2,...,t$. We denote by $U(m,t)$ the isomorphism classes of general point configurations with respect to this equivalence relation.
An important problem is to construct a suitable compactification for $U(m,t)$ which has good geometric properties.

Consider the  natural action of 
\begin{center}
    $PGL(m)\times (\mathbb{P}^{m-1})^t\longrightarrow (\mathbb{P}^{m-1})^t$
\end{center}
and assume that the big diagonal $\Delta$ is the set of all point configurations that are not in general position.

One can view $U(m,t)$ as the quotient space of $(\mathbb{P}^{m-1})^t-\Delta$ by  $PGL(m)$ and construct various compactifications via geometric invariant theory. However, none of these quotients is canonical, and choosing one over another offers no  special advantage. Thanks to geometric invariant theory \cite{DH98,Th94}, 
there are only finitely many such quotients, and they form an inverse system. Therefore, to obtain  a canonical compactification, we can take their inverse limit denoted by
 $M(m,t)$.

Alternatively, Kapranov’s Chow quotient\footnote{ Following \cite{TevSch}, sometimes we use the term Kapranov’s Chow quotient instead of Chow quotient.} can also be defined for the action of a reductive  algebraic group $G$ on an algebraic variety $X$ \cite{Kap1}. We denote by 
$X(m,t)$
 Kapranov’s Chow quotient for the natural action of $PGL(m)$ on $(\mathbb{P}^{m-1})^t$. We should mention that there are also other nice geometric compactifications for $U(m,t)$ such as the one related to Mustafin join introduced in 
\cite{TevSch} and \cite{GP}.

	At the beginning of our paper, we denoted  
the inverse limit
and the chow quotient
by
 $M(m,t)$
  and 
   $X(m,t)$
respectively and emphasize that they are  compactifications of $U(m,t)$. We want to use these notations multiple times, we should mention that  we use them in this way to be compatible with previous papers in these areas.

\begin{notation}

	 Since this paper is an attempt to generalize  
	\cite{BH}, we denote  the compactification provided by the  inverse limit by 
	$M(m,t)$ . Similarly, we use 
	$X(m,t)$ for the Kapranov-Chow quotient 
	 as in the thesis
	 \cite{luxton} and papers 
	 \cite{TevSch},\cite{GEO}. Both of them are compactifications of $U(m,t)$.
\end{notation}

We  study the relationship between the inverse limit 
  $M(m,t)$ and the Kapranov’s Chow quotient $X(m,t)$.
These two spaces originate from different constructions, but despite this, they share many similarities that lead one to suspect  they might actually be the same thing.

One of the challenges that makes studying this relationship difficult is that Kapranov’s Chow quotient is always irreducible, whereas the inverse limit is not necessarily so and can have multiple components. The direct relationship between these two has not been studied; instead, the connection between the Kapranov’s Chow quotient and the main irreducible component of the inverse limit called the limit quotient has been investigated.

  Historically, first Kapranov, Sturmfels, and Zelevinsky \cite{kap2} proved that if $X$ is a projective toric variety  with torus $T$ and if $G$ is a subtorus of $T$ then Kapranov’s Chow quotient and the limit quotient are isomorphic. Later, more general results were published for the case where $G$ is a torus acting on a projective variety X.  Yi Hu proved in \cite{Hu} that in this case Kapranov’s Chow quotient and the limit quotient are homeomorphic and   Baker, Hausen, and Keicher \cite{Baker} showed that they are isomorphic up to normalization. To the best of our knowledge, there are no direct results between   Kapranov’s Chow quotient $X(m,t)$ and the inverse limit  $M(m,t)$ so far,  even for $m=3$.

In this paper, we prove the inverse limit  $M(3,9)$ and  the Kapranov-Chow quotient $X(3,9)$ are not isomorphic. During the proof of this theorem, we establish a combinatorial criterion that says when two matroid polytopes intersect each other in a face-fitting manner. Furthermore, we  introduce a stratification
 of the
inverse limit  $M(3,t)$ 
and also construct the analogous deletion and contraction maps for the inverse limit 
 $M(m,t)$
corresponding to those in Kapranov’s Chow quotient 
 $X(m,t)$.

A stratification of $X(m,t)$ can be defined using the  following definitions.

\begin{definition} 
The so called hypersimplex $\Delta(m,t)$ is a convex polytope defined as below:

\begin{center}
    	$\Delta(m,t)= 
	\left\{(x_{1},x_{2},...,x_{t})\in \mathbb{R}^t:x_{1}+...+x_{t}=m, 0\le x_{i}\le 1\right\}$  
\end{center}

\end{definition}

\begin{definition} 
Assume that t vectors
$f_1,...,f_t$
span 
$\mathbb{C}^m$ as a $\mathbb{C}$-vector space. A subset $I\subseteq \left\{1,...,t\right\}$
is called \emph{independent} with respect to these vectors if the set $\left\{f_i:i\in I\right\}$
is linearly independent over $\mathbb{C}$.
\end{definition}

\begin{definition}
Assume again that vectors 
$f_1,...,f_t$
span 
$\mathbb{C}^m$. The \emph{linear matroid} represented by the vectors 
$f_1,...,f_t$ in $\mathbb{C}^m$ is the pair 
$P=(\left\{1,...,t\right\},\varGamma)$,
where 
$\varGamma$
is the set of all independent sets. The number $m$ is called the \emph{rank} of $P$.
\end{definition}

\begin{definition}\label{isomat}
    Two linear matroids 
$P=(\left\{1,...,t\right\},\varGamma)$ and 
$P^\prime=(\left\{1,...,t\right\},\varGamma^\prime)$
are isomorphic if there is a bijective map 
$\varphi:\left\{1,...,t\right\}\to \left\{1,...,t\right\}$
     such that 
for every subset
$I\subseteq\left\{1,...,t\right\}$, 
     $I\in \varGamma$
if and only if 
     $\varphi(I)\in \varGamma^\prime$.
\end{definition}

\begin{definition}
If 
$P=(\left\{1,...,t\right\},\varGamma)$
is a linear matroid represented by vectors 
$f_1,...,f_t$ in $\mathbb{C}^m$, a subset 
$I\subseteq \left\{1,...,t\right\}$ is called a \emph{basis} if the vectors 
 $\left\{f_i:i\in I\right\}$
form a basis for $\mathbb{C}^m$. We denote the set of all bases by $\beta(P)$.
\end{definition}

\begin{notation}

Let $e_1,...,e_t$ be standard basis vectors of $\mathbb{R}^t$. Suppose $I\subseteq \left\{1,...,t\right\}$, $1\leq l<m$ and $\theta=(\theta_1,...,\theta_t) \in \mathbb{R}^t$.
    \begin{center}
        \begin{enumerate}
            \item 
$e_I=\sum\limits_{i\in I} e_{i}$

            \item 
$\theta(I)=\theta_I=\sum\limits_{i\in I} \theta_{i}$
            \item 
 $W^l_I=\left\{(\theta_1,...,\theta_t)\in \mathbb{R}^t : \sum\limits_{i\in I} \theta_{i}=l \right\}$ 
            \item 
   $W_I^{\le l}=\left\{(\theta_1,...,\theta_t)\in \mathbb{R}^t : \sum\limits_{i\in I} \theta_{i}\leq l \right\}$

            \item 
     $W_I^{\ge l}=\left\{(\theta_1,...,\theta_t)\in \mathbb{R}^t : \sum\limits_{i\in I} \theta_{i}\geq l \right\}$

     \item  For a vector $\vec{d}=(d_0,...,d_{t})$, we put 
     $\theta(\vec{d})=\sum\limits_{i=1}^t\theta_i d_i$.
        \end{enumerate}
    \end{center}
\end{notation}

  \begin{notation}
  	Let $P=(p_1,p_2,...,p_t)$ be a point configuration in $\mathbb{P}^2$ and $I\subseteq \left\{1,2,...,t\right\}$ is a subset. If all points indexed by $I$ coincide, we denote their common position on the plane by $P_I$. 
  \end{notation}

\begin{definition}
The \emph{Matroid polytope} of a linear matroid $P=(\left\{1,...,t\right\},\varGamma)$ is the convex hull of points $e_I$ with $I\in \beta(P)$. It is a polytope  in $\mathbb{R}^t$ and is denoted by $M_P$. Every point configuration determines a matroid polytope.
\end{definition}

\begin{proposition}\label{matpolin}
    The matroid polytope of a linear matroid $P=(\left\{1,...,t\right\},\varGamma)$ is defined by the inequalities

    \begin{center}
    $\theta(I)\leq r_{P}(I)$    
    \end{center}

    for every subset
$I\subseteq\left\{1,...,t\right\}$.
    
\end{proposition}

\begin{proof}
    For a proof, see
    \cite[Theorem 2]{matpol} or
    \cite[Theorem 4.22]{Alex}.

\end{proof}

\begin{definition}
A collection of matroid polytopes $\left\{Q_j: j\in J\right\}$ in $\mathbb{R}^t$ is a \emph{matroid decomposition} of $\Delta(m,t)$
if $\bigcup\limits_{j\in J} Q_j=\Delta(m,t)$ and they intersect face-fitting; i.e., for each  pair of $Q_i$ and $Q_j$ , $Q_i\cap Q_j$ is either empty or a face of both $Q_i$ and $Q_j$.
\end{definition}

\begin{definition}
    If $P=(\left\{1,...,t\right\},\varGamma)$ is a linear matroid represented by vectors 
$f_1,...,f_t$ in $\mathbb{C}^m$ and $I\subseteq \left\{1,...,t\right\}$, the \emph{rank} of $I$, denoted by $r_P(I)$ is the dimension of the subspace generated by  vectors $f_i$ for $i\in I$.
\end{definition}

We need the following property of the rank function for linear matroids:

\begin{lemma}\label{rank}
    Let $P=(\left\{1,...,t\right\},\varGamma)$ be a linear matroid represented by vectors 
$f_1,...,f_t$ in $\mathbb{C}^m$. For any subsets $I,J\subseteq \left\{1,...,t\right\}$, we have:

\begin{center}
    $r_{P}(I\cup J)+r_{P}(I\cap J)\leq r_{P}(I)+r_{P}(J)$
\end{center}
\end{lemma}

\begin{proof}
    For a proof of this result, we refer the reader to Oxley's book,
    \cite[Lemma 1.3.1]{Ox}.
     
\end{proof}
A theorem of Kapranov( \cite[Proposition 1.2.11]{Kap1}) states that if 
 $Z=\sum c_{i} Z_{i}$
 is a cycle from 
$X(m,t)$, then there is a matroid polytope associated  with
each component 	
$Z_{i}$,
and these polytopes form a matroid decomposition of the hypersimplex
	$\Delta(m,t)$ (see  Theorem \ref{theo6}).
In \cite{Kap1}, Kapranov defined a stratification for 
$X(m,t)$, whose strata he called
 Chow strata. We recall the definition here. 
\begin{definition}
    Two cycles $Z,Z^\prime\in X(m,t)$ are called equivalent if they determine the same matroid decomposition of $\Delta(m,t)$. The equivalence classes of this relation are called Chow strata.
\end{definition}
We would like to compare the different matroid decompositions of $\Delta(m,t)$ with the points of the inverse limit. In Section 3, we will define a stratification of the inverse limit, whose strata we call  the limit strata.
For the  natural action of $PGL(m)$ on $(\mathbb{P}^{m-1})^t$
, linearizations with nonempty GIT quotients can be encoded with weights in $\Delta(m,t)$.
For each stability condition $\theta \in \Delta(m, t)$, there is a moduli space $M^\theta$, called the GIT quotient with respect to the weight $\theta$. In \cite{Kap1}, Kapranov constructed  natural algebraic morphisms 

\begin{center}
    $X(m,t) \longrightarrow M^\theta$
\end{center}
 which send a point 
$Z=\sum c_{i} Z_{i}$
 to the corresponding component 
  satisfying the conditions related to the weight $\theta$. 
 The precise definition of this map will be given later. 
 Thaddeus proved in \cite[Corollary 7.2]{Th99} that, for any reductive algebraic group action on a projective variety, there exists an algebraic
 morphism from the Kapranov-Chow quotient to the inverse limit of its GIT quotients. He also stated that this map is neither injective nor surjective in general. We will prove it is a closed embedding in the case of point configurations:

 \begin{theorem}\label{theo7}
 	
 	Kapranov morphisms
 	$X(m,t) \longrightarrow M^\theta$ fit together to obtain  a closed embedding 
 	
 	\begin{center}
 		$X(m,t)\longrightarrow M(m,t)$.
 	\end{center}

 \end{theorem}

 	The morphism considered in \ref{theo7}, is not always an isomorphism:
 \begin{theorem}\label{theo3}
 	The Kapranov-Chow quotient  $X(m,t)$ and the inverse limit  $M(m,t)$ are isomorphic
 	if $m=2$ or $m=3$ and $t=5$, but they are not isomorphic when $m=3$, $t=9$.
 \end{theorem}

 As stated in the introduction of the paper, we have only finitely many different quotients, i.e., we have only finitely many moduli spaces 
$M^\theta$
when 
$\theta$
varies over $\Delta(m,t)$. In fact we have walls 
$W^l_I$ for 
$I\subseteq \left\{1,...,t\right\}$ , $1\leq l<m$ and they decompose the hypersimplex 
 $\Delta(m,t)$ into finitely many chambers. For each chamber in this decomposition, we have a distinct moduli space.
   We can specify a representative $\theta$ for each chamber, this representative determines the corresponding moduli space $M^\theta$.
   We can see  that the inverse limit
   $M(m,t)$
   is a closed subvariety of
   $\prod\limits_{\theta\in C(m,t)}  M^\theta$,
    where 
    $C(m,t)$  is the set which has exactly one weight as a representative from each chamber. In this way, we can denote each element of the inverse limit 
    $M(m,t)$
    by
    $(\varphi_{\theta})_{\theta\in C(m,t)}$.  For simplicity of presentation, we can display repeated elements only once, some of the  
    $\varphi_{\theta}$
    may be equal even though the representatives of chambers  $\theta$ are different.

\begin{construction}
	
	For each tuple 
		$\Phi=(\varphi_{\theta})_{\theta\in C(m,t)}$
	in the inverse limit
	 $M(m,t)$,
	we define a map 
	
	\begin{center}
	
	$d_\Phi:C(m,t) \longrightarrow (\mathbb{P}^{m-1})^t$
	
	$
	\theta \mapsto \varphi_{\theta}
	$
		
\end{center}
	
	We can define 
	$P_\Phi$
	as the image of $d_\Phi$ which is finite, since $C(m,t)$ is a finite set.  If we have only $q$ distinct representations in the tuple $\Phi$, we write
	
	\begin{center}
			$P_\Phi=\left\{ P_1 , ... , P_q\right\}$.
		
	\end{center}
	
	Here the representations $P_i$ can be thought as a point configuration with parameters $m,t$ and we can also denote the tuple 
	$\Phi=(\varphi_{\theta})_{\theta\in C(m,t)}$
	 by 
	 	$(P_i)_{i=1}^q$. With these explanations ,
	 	when we say 
	 	$(P_i)_{i=1}^q$ is a point of inverse limit, we mean that we have a tuple of point configurations
	 	such that all of them
	 	together form a single element of the inverse limit.

	 	\begin{remark}
	 		With the notation above, we do not lose any information. In fact, 
	 		Lemma \ref{stabil}  implies that the map below is injective where $\mathcal{P}((\mathbb{P}^{m-1})^t)$
	 		is the power set of
	 		$(\mathbb{P}^{m-1})^t$:

	 		\begin{center}
	 			
	 			$M(m,t) \longrightarrow \mathcal{P}((\mathbb{P}^{m-1})^t)$
	 			
	 			$
	 			\Phi \mapsto P_{\Phi}
	 			$
	 			
	 		\end{center}

	 	\end{remark}

\end{construction}

\begin{theorem}\label{facefit}
	Let $m=2$ or $m=3$,  and  suppose that
	$(P_i)_{i=1}^q\in M(m,t) $, 
	then, the matroid polytopes 
	$(M_{P_i})_{i=1}^q $
	form a matroid decomposition of the hypersimplex
	$\Delta(m,t)$.
\end{theorem}

To prove Theorems \ref{facefit} and \ref{theo7},
we need to establish some combinatorial facts regarding the intersections of matroid polytopes.
We regard point configurations and their corresponding linear matroids as identical unless we state otherwise.

\begin{definition}\label{sepwall}
    We say point configurations   $P_i=(p^i_1,...,p^i_t)$ and $P_j=(p^j_1,...,p^j_t)$ with parameters $m,t$ are \emph{separated by the wall $W^l_I$} for $I\subseteq \left\{1,2,...,t\right\}$ and $1\leq l<m$, if

    \begin{center}
          $M_{P_i}\subseteq W_I^{\le l}$ and $M_{P_j}\subseteq W_I^{\ge l}$.
    \end{center}

\end{definition}
According to Proposition \ref{matpolin},  we should have $r_{P_i}(I)\leq l$ and $r_{P_j}(I^c)\leq m-l$.

\begin{definition}\label{compdefeq}
	Let the point configurations $P_i$ and $P_j$ with parameters $m,t$ are  \emph{separated by only the wall $W^l_I$}, we say $P_i$ and $P_j$ satisfy the 
	\emph{compatibility condition with respect to  $W^l_I$} if:
	\vspace{3mm}
	
	(1) 
			$r_{P_j}(J\cup I^c)=r_{P_i}(J)+(m-l)  \quad \forall J\subseteq I$

		(2) 
	$r_{P_i}(J\cup I)=r_{P_j}(J)+(l) \quad  \forall J\subseteq I^c$

\end{definition}

Now we can state the combinatorial criterion for matroid polytopes which intersect face-fitting:

\begin{theorem}\label{theo4}
Let $m=2$ or $m=3$,  assume $P_i$ and $P_j$ are two point configurations 
with parameters $m,t$
 and they are separated by only one wall $W_I^l$, the following conditions are equivalent:
\begin{itemize}
    \item 

The matroid polytopes $M_{P_i}$ and $M_{P_j}$ intersect face-fitting.
    \item 
     Point configurations $P_i$ and $P_j$ satisfy the compatibility condition with respect to $W^l_I$ as defined in \ref{compdefeq}.
\end{itemize}
\end{theorem}

We conjecture that the  above theorem holds for all $m\geq2$.

We will also use the language of quiver representations and their moduli to formulate notions such as stability and chamber structures in a more convenient way.

\section{Chow quotient for point configurations in projective spaces}

In this section, we review the definition of  Kapranov’s Chow quotient in general and restate some results from \cite{Kap1} regarding the particular case of point configurations in projective spaces.
	Let $G$ be a reductive algebraic group acting on an algebraic variety $X$ over the complex numbers $\mathbb{C}$. We are interested in Kapranov’s Chow quotient of this action which we are going to define.
	It can be shown that there  always exists an open G-invariant subset $U\subseteq X$ such that for all $x\in U$, the orbit closures $\overline{G.x}$  have the same dimension $r$ and the same homology class $\delta$. We can take $U$ small enough so that the quotient $U/G$ exists. It is well known that cycles of dimension $r$ and homology class $\delta$ form a projective variety $C_r(X,\delta)$ called the \emph{Chow variety}.
	 Thus, this defines an embedding of $U/G$ into the Chow variety $C_r(X,\delta)$.
  
     \begin{definition}\label{Def2.1}
         	 \emph{Kapranov’s Chow quotient}
            $X//G$
            is defined as the closure of 
	$U/G$ inside the Chow variety $C_r(X,\delta)$.

     \end{definition}

With this notation, 
$X(m,t)$
is the quotient
$(\mathbb{P}^{m-1})^t//PGL(m)$, making it  a projective algebraic variety.
The space $U(m,t)$,
which classifies point configurations in general position, serves 
as the open part 
$U$
in the definition above.
In fact, the closures of generic orbits have dimension
$(m^2-1)$
and their homology class is $\delta$ as indicated in Proposition 2.1.7 of
\cite{Kap1}.

It should be mentioned that the space
$X(m,t)$
has also been investigated by Alexeev in a more general setting
\cite{Alex}, and by Hacking, Keel, and Tevelev 
\cite{HKT} via different approaches.
 Another important space constructed via 
Kapranov’s Chow quotient is called the Chow quotient of  Grassmannians. This occurs when we consider $X=G(m,t)$, the Grassmannian of $m$-dimensional linear subspaces in $\mathbb{C}^t$ and $G=(\mathbb{C}^*)^t/\mathbb{C}^*$. We need to restate some facts about $X//G$ and its relation to $X(m,t)$.
\begin{definition}\label{2.2}
    According to \cite{Kap1}, for any subset
    $I\subseteq \left\{1,2,...,t\right\}$, let $L_I$ be the subspace of $\mathbb{C}^t$ defined by $\left\{x_i=0:i\in I\right\}$. A subspace $L\in G(m,t)$ is called \emph{generic} if $L\cap L_I=0$ for every $m$-element subset $I\subseteq\left\{1,2,...,t\right\}$.
\end{definition}

The open part of definition 
\ref{Def2.1} would be the subset $G^0(m.t)$, the space of all generic subspaces.

\begin{definition}
     According to \cite{Kap1}, a basis (in the matroid-theoretic sense) of a subspace $L\in G(m,t)$ is a $m$-element subset $I\subseteq\left\{1,2,...,t\right\}$ such that 
$L\cap L_I=\left\{0\right\}$.

\end{definition}

\begin{definition}
     According to \cite{Kap1}, the polytope $M(L)$ for a subspace $L \in G(m,t)$ is defined  as the convex hull of $e_I$, where 
     $I\subseteq\left\{1,2,...,t\right\}$
     ranges over all bases of $L$.
\end{definition}
In \cite[Theorem 2.2.4]{Kap1},
 Kapranov used the Gelfand-MacPherson correspondence 
to obtain the isomorphism below:

\begin{center}
\begin{equation}
G(m,t)//((\mathbb{C}^*)^t/\mathbb{C}^*)\cong
(\mathbb{P}^{m-1})^t//PGL(m)
  \label{iso}
\end{equation}
\end{center}

By definition, each element of $X//G$ is a cycle
$Z=\sum c_{i} Z_{i}$, and by   \cite[Theorem 0.3.1]{Kap1} each component $Z_i$ is the closure of a $G$-orbit.

\begin{proposition}[\cite{Kap1}]\label{theo6}
    If $Z=\sum c_{i} Z_{i}$ is a cycle from $X(m,t)$ then: 
    \begin{enumerate}
        \item 
    Each $c_i$ is either $0$ or $1$.
        \item 
            Each $Z_i$ is the closure of a  $(m^2-1)$-dimensional $PGL(m)$-orbit, in fact $Z_i=\overline{PGL(m).P_i}$ where $P_i$ is a point configuration $(p^i_1,...,p^i_t)$.
        \item 
         The matroid polytopes
$M_{P_i}$
form a matroid decomposition of the hypersimplex 
$\Delta(m,t).$
         
    \end{enumerate}
    
\end{proposition}

\begin{proof}
Parts (1) and (2) are proven in Theorem 2.2.6 of the reference \cite{Kap1}. To see part (3), use the isomorphism \ref{iso} and denote again by $Z$, the corresponding cycle of $Z$ in $G(m,t)//((\mathbb{C}^*)^t/\mathbb{C}^*)$.
Assume $Z_i$ is the closure of the orbit $Z_i^\prime$ and $L_i\in Z_i^\prime$. It is proven in  Proposition 1.2.11 of the reference \cite{Kap1} that the polytopes $M(L_i)$ form a matroid decomposition of the hypersimplex 
$\Delta(m,t)$. Thus, the only thing we need to show is that the polytopes $M(L_i)$ and $M_{P_i}$ coincide. This is easy to see, because the subset $I\subseteq\left\{1,2,...,t\right\}$ is a basis for the subspace $L_i$ if and only if it is a basis for the matroid $P_i$.
\end{proof}

Consider  a point configuration
$(p_1,...,p_t)\in U(m,t)$,
one can either forget the point $p_i$ or project from it to get a point configuration in $U(m,t-1)$ or $U(m-1,t-1)$ respectively.
These operations are analogous to the
 \emph{deletion} and \emph{contraction} on the corresponding linear matroids.
 In  \cite[Theorem 1.6.6]{Kap1}, Kapranov proved that these operations can be extended to  the Chow quotient 
 to define the   following maps:

\begin{proposition}[\cite{Kap1}]\label{forgetchow}
For each $i=1,...,t$  there are algebraic morphisms
\begin{center}
    $X(m,t)\longrightarrow X(m,t-1)$
\end{center}

\begin{center}
  $X(m,t)\longrightarrow X(m-1,t-1)$
\end{center}

called deletion and contraction maps.
\end{proposition}

\begin{proof}
 In \cite{Kap1},  Kapranov proves that such maps are morphisms of algebraic varieties for 
$
G(m,t)//((\mathbb{C}^*)^t/\mathbb{C}^*)$. Using the isomorphism \ref{iso}, the same result can be established for
$X(m,t)$.
\end{proof}

Another theorem by Kapranov connecting the Chow quotients to the GIT quotients will be needed.
We refer to \cite{Mumford} for further details and definitions concerning stability and GIT quotients.
Let $\mathcal{L}$ be a line bundle which is a linearization of the action of $G$ on $X$ as defined above. The GIT quotient $(X/G)_\mathcal{L}$ is a projective variety that
classifies the orbits in $X$ which are semistable with respect to $\mathcal{L}$ up to $S$-equivalence.

In \cite[Theorem 0.4.3]{Kap1}, Kapranov proved that if 
$Z=\sum c_{i} Z_{i}$
is a cycle from 
$X//G$, then at least one orbit contained in 
$\operatorname{supp}(Z)=\bigcup\limits_{i} Z_i$ is semistable with respect to $\mathcal{L}$, and all such orbits represent the same class in
 $(X/G)_\mathcal{L}$.
 In this way, Kapranov defined a map 
 \begin{center}
 $X//G\longrightarrow (X/G)_{\mathcal{L}}$    
 \end{center}
 which sends 
$Z=\sum c_{i} Z_{i}$
 to the point in  $(X/G)_{\mathcal{L}}$
represented by any  orbit in $\operatorname{supp}(Z)$
that is semistable with respect to $\mathcal{L}$.

 We restate Theorem 0.4.3 in \cite{Kap1}:

\begin{proposition}[\cite{Kap1}]\label{gitprop}
     Let $G$ be a reductive  algebraic group acting on a projective variety $X$ and   $\mathcal{L}$ be   a linearization. Suppose that there are $\mathcal{L}$-stable orbits, then the map defined above is a regular birational  algebraic morphism.

\end{proposition}

 We will introduce the notions related to stability,  semistability, and GIT quotients in the language of quiver representations, as this framework is required for our specific problem.

 \section{Inverse limit for point configurations in projective spaces}
 
This chapter constitutes the heart of this paper.
We are going to use quiver representations and GIT to study the classification of point configurations in projective spaces.  First, we introduce some necessary definitions about quivers and their representations.
 A very useful reference for the relation between GIT and quiver moduli is the paper \cite{BH}.
\begin{definition}
    A \emph{quiver} is a finite directed graph $Q=(Q_{0},Q_{1})$ where $Q_{0}$ is the set of vertices and $Q_{1}$ is the set of arrows. We denote the tail and the head of an arrow $a\in Q_{1}$ by $ta$ and $ha$.
\end{definition}

\begin{definition}
     A \emph{representation} of  the quiver $Q=(Q_{0},Q_{1})$ is the association of a vector space $V(x)$ with each vertex $x\in Q_{0}$ and a linear map $V(a):V(ta)\to V(ha)$ with each arrow $a\in Q_{1}$.
 
\end{definition}

\begin{definition}
 
 An \emph{isomorphism} between two representations $V$ and $W$ of a quiver $Q$ is given by an isomorphism $\phi(x):V(x)\to W(x)$ for each vertex $x\in Q_{0}$, such that for each arrow $a\in Q_{1}$,
 $\phi(ha)\circ V(a)=W(a)\circ \phi(ta)$.  
\end{definition}

\begin{definition}
 Let $V$ be a representation of a quiver  $Q=(Q_{0},Q_{1})$. Its \emph{dimension vector} is defined by 
$\vec{d}=\dim(V)=(\dim (V(x)))_{x\in Q_{0}}\in \mathbb{N}^{Q_0}$.
\end{definition}

\begin{definition}
A dimension vector  $\vec{d^\prime}=(d_0^\prime,...,d_{t}^\prime)$ of the representation $V$ is a \emph{subdimension vector} of $\vec{d}=(d_0,...,d_{t})$ if $d_i^\prime\leq d_i$ for all $i=0,1,...,t$ and we denote this by $0\leq \vec{d^\prime} \leq \vec{d}$.
\end{definition}

Quiver representations with a fixed dimension vector $\vec{d}=(d(x))_{x\in Q_{0}}$ are in one-to-one correspondence with the points of the \emph{representation space}:

\begin{center}
	$R(Q,\vec{d}):=\bigoplus\limits_{a\in Q_{1}}\Hom( V(ta),V(ha))$.
\end{center}

There is a natural action of the group $G(\vec{d})=\prod\limits_{x\in Q_{0}} GL(d(x))$ on the representation space $R(Q,\vec{d})$. Studying different quotients of this action is one of the important subjects of the theory of quiver moduli.

We can visualize $t$ points in the projective space $\mathbb{P}^{m-1}$
as the quotient space of this action for the subspace quiver with dimension vector $\vec{d}=(m,1,1,...,1)$ as shown in the picture below:

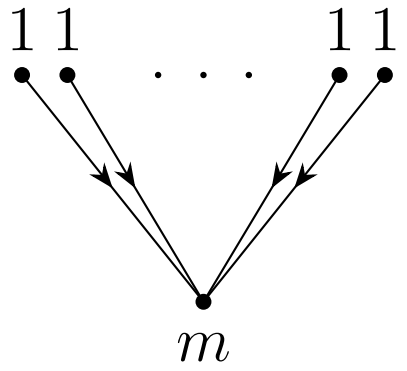
\begin{center}
\begin{tikzpicture}[
    scale=0.3,
    >=Stealth,
    midarrow/.style={
        decoration={
            markings,
            mark=at position 0.5 with {\arrow{>}}
        },
        postaction={decorate}
    }
]

    \draw[midarrow] (14,10) -- (18,5);
    \draw[midarrow] (15,10) -- (18,5);
    \draw[midarrow] (21,10) -- (18,5);
    \draw[midarrow] (22,10) -- (18,5);

    \fill(14,10) circle (5pt);
    \fill(15,10) circle (5pt);
    \fill(21,10) circle (5pt);
    \fill(22,10) circle (5pt);
    \fill(17,10) circle (2pt);
    \fill(18,10) circle (2pt);
    \fill(19,10) circle (2pt);
    \fill(18,5) circle (5pt);

    \node at (18,4){$m$};
    \node at (14,11){1};
    \node at (15,11){1};
    \node at (21,11){1};
    \node at (22,11){1};
\end{tikzpicture}
\end{center}

We denote this quiver by $Q(m,t)$. To get more interesting quotients, one can define the notion of stability with respect to weights.

\begin{definition}

Let $V$ be a  representation of a quiver $Q$ and 
$\theta=(\theta(x))_{x\in Q_{0}}\in \mathbb{Q}^{Q_0}$ a weight. The representation $V$ is called $\theta$-\emph{semistable} ( resp. $\theta$-\emph{stable}) if 
\begin{center}

$\theta(\vec{d})=\sum\limits_{x\in Q_{0}}\theta(x) d(x)=0$ 
	
\end{center}
and for every subrepresentation $V^{\prime}\subseteq V$  of dimension vector $\vec{d^\prime}$ we have $\theta(\vec{d^\prime})\le 0$ (resp. $\theta(\vec{d^\prime})<0$ for every nonzero proper subrepresentation).
\end{definition}

Assume $P$ is a representation of the subspace quiver $Q(m,t)$ with dimension vector $d=(m,1,1,...,1)$. The most important subrepresentations of $P$ are 
  those with subdimension vector $\vec{d^\prime} = (d^\prime_i)$ where $d^\prime_i = 1$ if $i\in I$ and $d^\prime_i = 0$ if $i\in I^c$
and $d^\prime_{0} = r_P(I)$  for every  subset $I\subseteq \left\{1,2,...,t\right\}$. In fact, to check the stability  condition, we only need to check such subrepresentations. If we have a weight
$\theta=(\theta_1,\cdots, \theta_t)\in \Delta(m,t)$, by saying that the representation $P$
 is $\theta-$ semistable, we mean it is 
 $(-1, \theta_1,\cdots, \theta_t)-$ semistable.

\begin{lemma}\label{stabil}
    If  $P$ is a representation of the subspace quiver with dimension vector $\vec{d}=(m,1,1,...,1)$ and $\theta\in \Delta(m,t)$, the following are equivalent.

    \begin{enumerate}
        \item 
$\theta\in M_{P}$
        \item 
$\theta(I)\leq r_{P}(I)$ for every subset  $I\subseteq \left\{1,2,...,t\right\}$
        \item 
        $P$ is $\theta-$semistable.
    \end{enumerate}
\end{lemma}

\begin{proof}

The equivalence between (2) and (3) is clear by definition.
    We can see this quiver representation as a linear matroid, then the equivalence between (1) and (2) is given by 
    Proposition \ref{matpolin}.
\end{proof}

\begin{definition}\label{sequiv}

Two $\theta$-semistable representations 
$V$ and $V^{\prime}$
of the quiver $Q$ are called S-\emph{equivalent} if there are filtrations in the category of 
$\theta$-semistable representations 

$0=V_0\subset V_1 \subset V_2 \subset ... \subset V_l=V$
and 
$0=V_0^{\prime}\subset V_1^{\prime} \subset V_2^{\prime} \subset ... \subset V_l^{\prime}=V^{\prime}$

with 
 $\theta$-stable quotients such that 
\begin{center}
	$\bigoplus\limits_{i} V_{i+1}/V_{i}\cong\bigoplus\limits_{i} V_{i+1}^{\prime}/V_{i}^{\prime}$.
\end{center}
Such filtrations are called Jordan-Hölder.

\end{definition}

Using GIT we can define 
the moduli space of 
$\theta$-semistable quiver representations up to S-equivalence and denote it by    
$M^\theta(Q,\vec{d})$. As known in the theory of GIT and quiver moduli, the parameter space of linearizations for the subspace quiver $Q(m,t)$ can be identified with the hypersimplex $\Delta(m,t)$.  Its partition into GIT-equivalence classes (Chambers) is given via walls
     $W^l_I$ 
for each $I\subseteq \left\{1,2,...,t\right\}$ and $1\leq l<m$.
One of the most important results in the variation of GIT, is that there are only a finite number of walls and chambers, thus there are only finitely many GIT equivalence classes and finitely many moduli spaces.
 By variation of GIT, there are maps between moduli spaces of nearby weights. In other words, if                  
 $\theta_{0}$ and $\theta$
 are  neighboring GIT equivalence classes such that each $\theta$-semistable representation is already a $\theta_0$-semistable representation, then
 there is a natural morphism
 
 \begin{center}
 	$\phi_{\theta,\theta_{0}}:M^\theta(Q,\vec{d})\longrightarrow M^{\theta_{0}}(Q,\vec{d})$.
 \end{center}.
 
 Using these morphisms, we can define the inverse limit 

\begin{center}
	$\varprojlim\limits_{\theta\hspace*{1mm} } M^\theta(Q,\vec{d})$
\end{center}
 In this setting,  a generic weight means that it lies on no wall.
We want to study this inverse limit for the subspace quiver $Q(m,t)$ which we  denote  by $M(m,t)$.
Since all 
$M^{\theta}(Q,\vec{d})$
are projective and their number is finite, the inverse limit is a projective algebraic variety.

Notice again that point configurations are identified with quiver representations for this quiver and dimension vector. 

\begin{lemma}\label{imp}
    Let $P_i$ be a point configuration with parameters $m,t$ and let $W^l_I$ be a wall for $I\subseteq \left\{1,2,...,t\right\}$ and $1\leq l<m$:

    \begin{enumerate}
        \item 
If $M_{P_i}\cap W^{<l}_I\neq \emptyset$ then $r_{P_i}(I^c)> m-l$.
        \item 
        If $M_{P_i}\cap W^{>l}_I\neq \emptyset$ then $r_{P_i}(I)> l$.
    \end{enumerate}
\end{lemma}

\begin{proof}
    We only prove  the first one, and the proof of the second one is similar. Assume  $r_{P_i}(I^c)\leq m-l$ and consider a weight $\theta\in M_{P_i}\cap W^{<l}_I $, i.e $\theta_I< l$. Since $\theta_1+...+\theta_t=m$, this implies $\theta_{I^c}>m-l$. Based on properties of matroid polytopes in Proposition \ref{matpolin}, we have $\theta_{I^c}\leq r_{P_i}(I^c)$. Thus we got a contradiction.
\end{proof}

For this particular quiver, to give an element of the inverse limit, we first should decompose the hypersimplex
	$\Delta(m,t)$
into different areas via walls $W^l_I$. So we have a decomposition of 
	$\Delta(m,t)$
into pieces and then consider one representation for each piece such that is stable with respect to weights inside this area. Being a point of the inverse limit means, all of these representations should be compatible.

\begin{proposition}\label{dec}
    Assume that
 $(P_i)_{i=1}^q\in M(m,t) $
is a point in the inverse limit and the $P_i$'s are pairwise distinct. Then the matroid polytopes associated to $P_i$, i.e $M_{P_i}$ form a decomposition of the hypersimplex 
$\Delta(m,t)$.
\end{proposition}

\begin{proof}
According to the properties of  
$\varprojlim\limits_{\theta\hspace*{1mm} } M^\theta(Q,\vec{d})$
for the subspace quiver  $Q(m,t)$ (see \cite[Proposition 1.16]{BH}), the hypersimplex   $\Delta(m,t)$ decomposes into $q$ pieces $Q_1,...Q_q$(each of which is a union of some chambers) where $Q_i$ is  the region  such that 
if
$\theta\in Q_i$ then $P_i$
is $\theta$-semistable. We claim $Q_i=M_{P_i}$,
lemma \ref{stabil} implies 
$Q_i\subseteq M_{P_i}$. 
For the other side 
we prove  if there is an index $j$ such that 
$ M_{P_i}\cap Q_j\neq \emptyset$ then 
$j=i$, i.e the only region  from the set 
$\left\{Q_1,...,Q_q\right\}$
which has non empty intersection with $M_{P_i}$ is $Q_i$. Since the areas 
$\left\{Q_1,...,Q_q\right\}$
cover the whole hypersimplex 
$\Delta(m,t)$, if we prove this claim, then it implies
$ M_{P_i}\subseteq Q_i$.
We use  a proof by contradiction. Assume there is an index $j\neq i$ such that
 the intersection of $ M_{P_i}$ with the interior of 
$Q_j$ is non empty. Without loss of generality we can assume that $Q_i$ and $Q_j$ are adjacent and 
$Q_i\cap Q_j$
is of codimension one.

 Since each  region in the set 
 $\left\{Q_1,...,Q_q\right\}$
  is a union of some chambers and 
chambers are obtained via walls $W^l_I$ , there are two chambers $C_i$ and $C_j$  intersect each other  in the wall $W^l_I$
for some 
$I\subseteq \left\{1,2,...,t\right\}$ and $1\leq l< m$, such that:

\begin{itemize}
	\item 
	$C_i\subseteq Q_i \subseteq  W^{\leq l}_I$,
	\item 
	$C_j\subseteq Q_j \subseteq W^{\geq l}_I$
	
\end{itemize}
Now take a $\tau \in C_i\cap C_j \subseteq W^l_I$
such that it does not lie on any other wall.

By the definition of the inverse limit,
there is  a point configuration $P_j$ such that is semistable with respect to all weights inside $Q_j$.
On the other hand,
$M_{P_i}\cap W^{<l}_I\neq \emptyset$ 
and 
$M_{P_i}\cap W^{>l}_I\neq \emptyset$ 
so according to the lemma
\ref{imp},  $r_{P_i}(I^c)> m-l$ and 
$r_{P_i}(I)> l$.
As a result, the Jordan-Hölder filtration
for $P_i$ (if exists) is 
$(0)\subseteq P_i $ with
respect to the weight $\tau$. But $P_i$ and $P_j$ should be compatible, i.e $P_i$ and $P_j$ should be $S$-equivalent  respect to $\tau$, so the associated graded representation of $P_j$ in the definition of 
$S$-equivalence should be the same as $P_i$. Thus $P_i$ and $P_j$ should be isomorphic and they represent the same point configuration which contradicts the initial assumption.

\end{proof}
 Thus the hypersimplex
$\Delta(m,t)$
is decomposed into $q$ matroid polytopes and the corresponding representations are those induced from the relevant linear matroids. Based on Theorem \ref{facefit} it would be a \emph{matroid decomposition} for $m=2$ or $m=3$. Now we are able to define a stratification for the inverse limit $M(m,t)$.

\begin{definition}
      Two points of the inverse limit $(P_i)_{i=1}^q ,(Q_j)_{j=1}^r\in M(m,t)$ are called equivalent if the associated decompositions of $\Delta(m,t)$ for $(P_i)_{i=1}^q$  and $(Q_j)_{j=1}^r$, are the same. Equivalence classes of this relation are called limit strata.

\end{definition}

We want to figure out what  it means for two point configurations $P_i$ and $P_j$ with parameters $m,t$ to be compatible as  part of an element of the inverse limit $M(m,t) $. Let $P_i$ and $P_j$ be configurations separated by only one wall $W^l_I$ as defined in
\ref{sepwall}. 
Compatibility in the inverse limit means for  weights $\theta_{i}\in M_{P_i}$, $\theta_{j}\in M_{P_j}$ and $\tau \in M_{P_i}\cap M_{P_j}$ we have $P_i\in M^{\theta_i}(Q,\vec{d})$, $P_j\in M^{\theta_j}(Q,\vec{d})$ and the images of $P_i$ and $P_j$ are the same in
$M^{\tau}(Q,\vec{d})$.
In fact, the following diagram is commutative:

\[
\begin{tikzcd}
M^{\theta_i}(Q,\vec{d}) \arrow[rd] & M^{\theta_j}(Q,\vec{d})\arrow[d] \\
& 	M^{\tau}(Q,\vec{d})
\end{tikzcd}
\]

This means the images of $P_i$ and $P_j$ should be 
 S-\emph{equivalent} in the category of $\tau$-semistable representations as defined in 
\ref{sequiv}. We consider their     Jordan-Hölder filtrations.
To work more convenient without indices, denote the corresponding quiver representation of $P_i$ by $M$ and corresponding quiver representation of $P_j$ by $N$. The maximal subrepresentation of $M$  is the
 subrepresentation with subdimension vector $\vec{d} = (d_i)$ where $d_i = 1$ if $i\in I$ and $d_i = 0$ if $i\in I^c$
and $d_{0} = l$. We
denote this subrepresentation by $M_1$.
The maximal subrepresentation of $N$  is the
subrepresentation with subdimension vector $\vec{d} = (d_i)$ where $d_i = 1$ if $i\in I^c$ and $d_i = 0$ if $i\in I$
and $d_{0} = m-l$. We
denote this subrepresentation by $N_1$. The corresponding filtrations of $M$ and $N$ are 

\begin{center}
$ (0)\subseteq M_1 \subseteq M $	
\end{center}
and
\begin{center}
	$ (0)\subseteq N_1 \subseteq N $	
\end{center}
 respectively. Now 
S-\emph{equivalence}
 implies 
 \begin{center}

 	$M_1 \bigoplus M/M_1 \cong N_1 \bigoplus N/N_1$
 	
 \end{center}
  thus we should have

 \begin{center}
 (A): $M_1\cong N/N_1$	
 
 (B): $N_1\cong M/M_1$
 \end{center}

 \begin{proposition}\label{cc}
 	Assume $P_i$ and $P_j$ are two point configurations with parameters $m,t$ separated by only one wall $W_I^l$ as defined in \ref{sepwall}.  Without loss of generality we can assume $r_{P_i}(I)=l$, then we have:
 	\begin{enumerate}
 		\item 	If $P_i$ and $P_j$ are compatible as a point of inverse limit $M(m,t) $ then the $P_i$ and $P_j$ satisfy the compatibility condition with respect to the wall $W^l_I$ as defined in \ref{compdefeq}.
 		
 		\item 
 		 If $P_i$ and $P_j$ satisfy the compatibility condition with respect to the wall $W^l_I$
         then  relations (A) and (B) hold as linear matroids(definition \ref{isomat}).
 		
 	\end{enumerate}

 \end{proposition}

\begin{proof}
	Assume $P_i$ and $P_j$ are compatible as a point  of inverse limit $M(m,t)$, this means relations (A) and (B) hold. We prove part (2) in definition \ref{compdefeq} and the proof is similar for (1). Now take a subset $J\subseteq I^c$, 
consider the natural map $\varPhi:L_{IJ}\to L_{IJ}/ L_I$ where $L_I$ is the subspace  of $\mathbb{C}^m$ generated by all points  indexed by $I$  and $L_{IJ}$
is 	
 the subspace of $\mathbb{C}^m$ generated by all points  indexed by $I\cup J$ in $P_i$.	By rank–nullity Theorem in linear algebra we have
 
 \begin{center}

 $	\dim(L_{IJ})=\dim(\im(\varPhi)) +\dim(\ker(\varPhi))$
 \end{center}
	
Notice that
	$r_{P_i}(J\cup I)=\dim(L_{IJ}) $
	,
	$\dim(ker(\varPhi))=\dim(L_I)=l$
	and (B) above implies that
	$r_{P_j}(J)=\dim(\im(\varPhi)) $. Now the rank-nullity Theorem implies (2) in \ref{compdefeq}.
	
	We start to prove (2), Assume $P_i $ and $P_j$ satisfy the compatibility condition (2) in the definition \ref{compdefeq} , i.e for $J\subseteq I^c$ we have
	
	\begin{center}
			$r_{P_i}(J\cup I)=r_{P_j}(J)+ l $
	\end{center}
	, in the other side  again by rank-nullity Theorem and notations above, we have 
		 
		 \begin{center}
		 	$	r_{P_i}(J\cup I)=\dim(\im(\varPhi)) + l$
		 \end{center}
		 
	By comparison between these two equations we have 
	$\dim(\im(\varPhi))=r_{P_j}(J)$
	but we have 
		$\dim(\im(\varPhi))=r_{M/M_1}(J)$
	and 
	$r_{P_j}(J)=r_{N_1}(J)$
	 thus we get 
	 $r_{M/M_1}(J)=r_{N_1}(J)$
	  for every subset $J\subseteq I^c$. Since both of $M/M_1$ and $N_1$ are matroids over $I^c$, this means that the two rank functions agree on both of them. Since matroids are determined completely by their rank functions, we can say 
	 $N_1$ and  $M/M_1$ are isomorphic  as linear matroids . In the similar way we can prove the relation (A) also holds as linear matroids.

\end{proof}

Being compatible in the inverse limit is an algebraic geometry concept, but  satisfying  the compatible condition is a completely combinatorial concept. In fact, one can consider part (2) of proposition \ref{cc} as a converse of part (1), but the converse of part (1) is wrong in general. However,  it is true for $m=2$.

\begin{remark}\label{gooood}
	Assume $P_i$ and $P_j$ are two point configurations with parameters $m,t$ separated by only one wall $W_I^l$ as defined in \ref{sepwall}:

	\begin{enumerate}
		\item 
			If $m=2$,  $P_i$ and $P_j$  are
	 compatible as a point of inverse limit $M(m,t) $ if and only if 
	$P_i$ and $P_j$ satisfy the compatibility condition with respect to the separating wall. 
	
	\item 
	In general, if $P_i$ and $P_j$
	satisfy the compatibility condition, this does not necessarily imply that 
	they are
	compatible as a point of inverse limit, e.g $m=3$ and $t=6$. 
	\item 
	
	If $m=3$ and $P_i$ and $P_j$   have this property that the contraction over every single one of their points have  at most three distinct points, then  we can say again 
	$P_i$ and $P_j$ are compatible as a point of inverse limit $M(m,t) $ if and only if 
	$P_i$ and $P_j$ satisfy the compatibility condition with respect to this separating wall.
		\end{enumerate}
\end{remark}  

\begin{proof}
For part (1), assume that $P_i$ and $P_j$ satisfy the compatibility condition,
	 we should prove that $P_i$ and $P_j$ are compatible as a point of inverse limit. By part (2) of proposition \ref{cc} relations (A) and (B) hold as  linear matroids. If $m=2$ then  both sides of these relations become one dimensional, thus relations (A) and (B) hold as quiver representations. For the counterexample of (2) in $m=3$ and $t=6$, simply consider the $P_i$ and $P_j$ as below:

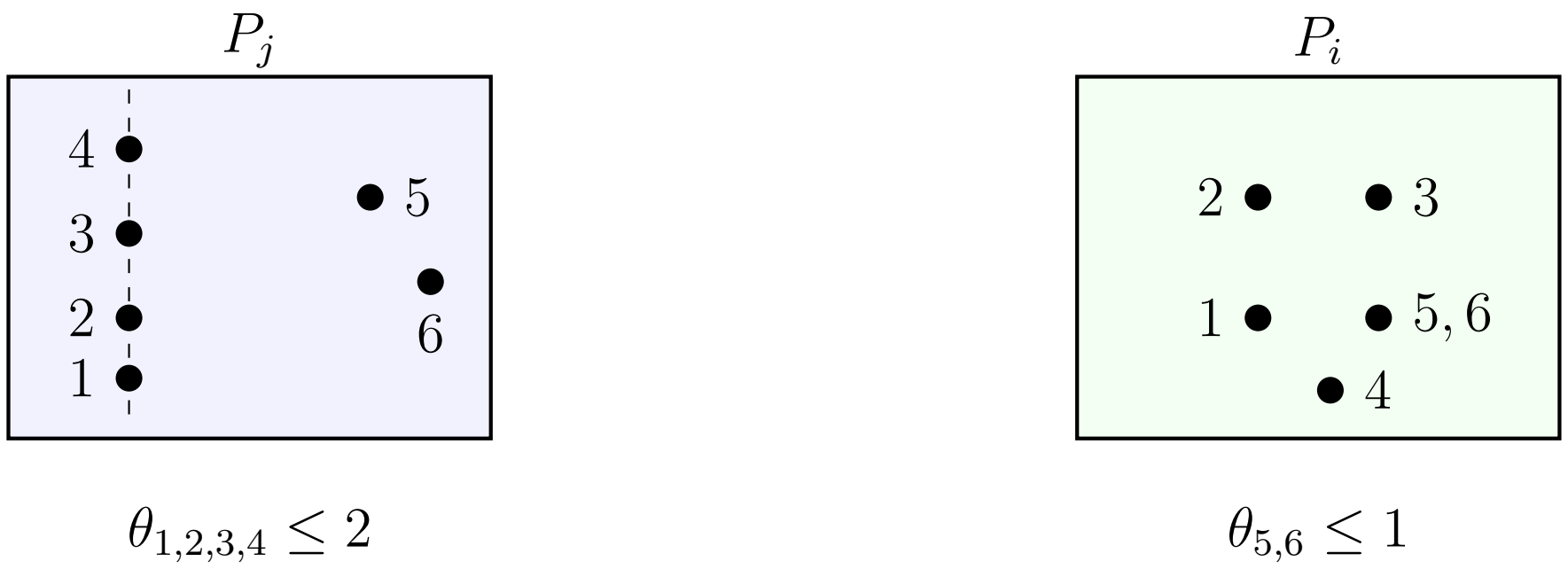
\begin{figure}[h]
	\centering
	
	\begin{minipage}[t]{0.45\textwidth}
		\centering
		\begin{tikzpicture}[scale=0.9]
			\draw[thick, fill=blue!5] (0,0) rectangle (4,3);
			\node at (2,3.3) {$P_j$};
			\node[circle,fill, inner sep=2pt, label={left:$2$}] (A) at (1,1) {};

\node[circle,fill, inner sep=2pt, label={left:$1$}] (A) at (1,0.5) {};

			\node[circle,fill, inner sep=2pt, label={left:$3$}] (B) at (1,1.7) {};

			\node[circle,fill, inner sep=2pt, label={left:$4$}] (C) at (1,2.4) {};
			
			\node[circle,fill, inner sep=2pt, label={right:$5$}] (D) at (3,2) {};
			
			\node[circle,fill, inner sep=2pt, label={below:$6$}] (E) at (3.5,1.3) {};

			\draw[dashed] (1,0.2) -- (1,2.9); 
		\end{tikzpicture}
		
		\vspace{0.3cm}
		$\displaystyle \theta_{1,2,3,4}\leq 2$
	\end{minipage}
	\hfill
	\begin{minipage}[t]{0.45\textwidth}
		\centering
		\begin{tikzpicture}[scale=0.9]
			\draw[thick, fill=green!5] (0,0) rectangle (4,3);
			\node at (2,3.3) {$P_i$};

			\node[circle,fill, inner sep=2pt, label={left:$1$}] (A) at (1.5,1) {};
			
			\node[circle,fill, inner sep=2pt, label={left:$2$}] (A) at (1.5,2) {};
			\node[circle,fill, inner sep=2pt, label={right:$3$}] (A) at (2.5,2) {};
            
\node[circle,fill, inner sep=2pt, label={right:$4$}] (A) at (2.1,0.4) {};
			\node[circle,fill, inner sep=2pt, label={right:$5,6$}] (A) at (2.5,1) {};

		\end{tikzpicture}
		
		\vspace{0.3cm}
		$\theta_{5,6}\leq 1$
	\end{minipage}
	
\end{figure}
The representations above satisfy the compatibility condition in the wall $\theta_{\left\{5,6\right\}}=1$
, but they are not necessarily compatible as a point of inverse limit. Because, as defined above of proposition \ref{cc}, $M/M_1$ and $N_1$ are both a projective line with 4 points on both of them and it is clear that they are not necessarily isomorphic.

Part (3), implies from the easy fact that every two projective lines with three points are isomorphic.

\end{proof}

Our next step is to show that there are deletion and contraction maps for the inverse limit  $M(m,t)$ analogous to the $X(m,t)$. Since the case $t=m+1$ is trivial, we  can assume that $t\geq m+2$ and also we assume $m\geq 3$  for contraction. Assume that $C(m,t)$  is the set which has exactly one weight as a representative from each chamber.
Notice that the inverse limit
$M(m,t)$
is a closed subvariety of
$\prod\limits_{\theta\in C(m,t)}  M^\theta$.
The hypersimplex 
$\Delta(m,t)$ has special facets ($\theta_i=0$) and ($\theta_i=1$) for $i=1,...,t$, which are isomorphic to $\Delta(m,t-1)$ and $\Delta(m-1,t-1)$ respectively. Thus 
$C(m,t-1)$ and $C(m-1,t-1)$ can be thought as a subset of $C(m,t)$. Now we are going to define some additional maps which can help us in this way. 

\begin{definition}\label{forgett}
For each $i=1,...,t$  the map
\begin{center}

    $\eta_i:\prod\limits_{\theta\in C(m,t)}  M^\theta\longrightarrow \prod\limits_{\theta\in C(m,t-1)}  M^\theta$

$
(\varphi_{\theta})_{} \mapsto (\varphi_{\theta}^{D_i})
$
\end{center}

is called \emph{deletion}
where
$\varphi_{\theta}^{D_i}$
%
 is obtained from the representation $\varphi_{\theta}$ by removing point $i$ from the configuration.

\end{definition}

\begin{definition}\label{prooj}
For each $i=1,...,t$  the map
\begin{center}

    $\gamma_i:\prod\limits_{\theta\in C(m,t)}  M^\theta\longrightarrow \prod\limits_{\theta\in C(m-1,t-1)}  M^\theta$

$
(\varphi_{\theta})_{} \mapsto (\varphi_{\theta}^{C_i})
$
\end{center}

is called  \emph{Contraction}
where
$\varphi_{\theta}^{C_i}$
 is obtained from the representation $\varphi_{\theta}$ 
by 
applying the map $\mathbb{C}^m\to \mathbb{C}^m/L_i$ where $L_i$ is the line representing the i-th point of the configuration.

\end{definition}

\begin{lemma}\label{map}
For each $i=1,...,t$  the maps 
$\eta_i$
and
$\gamma_i$
defined
in 
\ref{forgett} and \ref{prooj}, are 
morphisms of algebraic varieties.

\end{lemma}

\begin{proof}
The map
$\eta_i$ is a morphism of algebraic varieties as it is locally a projection map $(\mathbb{P}^m)^{t-(m+1)}\rightarrow (\mathbb{P}^m)^{t-1-(m+1)}$. Similarly $\gamma_i$ is also a morphism of algebraic varieties as
it is locally a projection map $(\mathbb{P}^m)^{t-(m+1)}\rightarrow (\mathbb{P}^{m-1})^{t-1-(m+1)}$.

\end{proof}

We need another lemma to prove that these morphisms can induce the similar morphism on the inverse limit.

\begin{lemma}\label{compone}
 Suppose
$(P_i)_{i=1}^q $ is a collection of distinct point configurations with parameters $m,t$ such that 
    $\bigcup\limits_{i} M_{P_i}=\Delta(m,t)$
and that their interior does not have  a nonempty  intersection.
Assume that any pair in this collection separated by a single wall are compatible as a point of  the inverse limit 
$M(m,t)$
then ,
$(P_i)_{i=1}^q \in  M(m,t)$.

\end{lemma}

\begin{proof}

We should prove that any pair $P_{i_0}$ and $P_{i_k}$ in this collection are compatible
as a point of the inverse limit
$M(m,t)$.
It is clear that there is a path $P_{i_0},P_{i_1},...,P_{i_k}$ from $P_{i_0}$ to $P_{i_k}$, such that  
$M_{P_{i_c}}$
and
$M_{P_{i_{c+1}}}$
are separated by a single wall for $c=0,...,k$. 
We use induction on the shortest path between two point configurations.  If two point configurations intersect each other in a single wall, then the shortest path between them  is $1$, so the base of induction holds by the hypothesis.
Based on the induction hypothesis
$P_{i_0}$
and 
$P_{i_{k-1}}$
are compatible as a point of the inverse limit and similarly this is true for 
$P_{i_{k-1}}$
and
$P_{i_k}$.
Now  fix
$\theta_{i_0}\in M_{P_{i_0}}$,
$\theta_{i_{k-1}}\in M_{P_{i_{k-1}}}$
and 
$\theta_{i_{0,k-1}}\in M_{P_{i_{k-1}}}\cap M_{P_{i_{0}}}$. 
Also fix 
$\theta_{i_k}\in M_{P_{i_k}}$,
$\theta_{i_{k-1,k}}\in M_{P_{i_{k-1}}}\cap M_{P_{i_{k}}}$ and 
$\theta_{i_{0,k}}\in M_{P_{i_0}}\cap M_{P_{i_k}}$
. The diagram below is commutative :

\[
\begin{tikzcd}[column sep=small, row sep=large]
{M^{\theta_{i_0}}} \arrow[dr] & & {M^{\theta_{i_{k-1}}}} \arrow[dl] \arrow[dr] & & {M^{\theta_{i_k}}} \arrow[dl] \\
& {M^{\theta_{i_{0,k-1}}}} \arrow[dr] & & {M^{\theta_{i_{k-1,k}}}} \arrow[dl] & \\
& & M^{\theta_{i_{0,k}}} & &
\end{tikzcd}
\]

As a result of the induction hypothesis we can see 
$P_{i_0}$
 and
 $P_{i_k}$
 are also compatible as a point of inverse limit. Thus 
$(P_i)_{i=1}^q\in M(m,t)$.
 
\end{proof}

\begin{theorem}\label{mor}
   The \emph{Deletion} and \emph{Contraction} maps defined in the definitions \ref{forgett} and \ref{prooj} induce well-defined  algebraic morphisms
   \begin{center}
$
M(m,t) \longrightarrow M(m,t-1)
$

$
M(m,t) \longrightarrow M(m-1,t-1)
$

\end{center}
   
   on the inverse limit.
\end{theorem}

\begin{proof}
    To see that these maps are well-defined we should prove that $(\varphi_{\theta}^{D_i})\in M(m,t-1)$ in definition \ref{forgett} and $(\varphi_{\theta}^{C_i})\in M(m-1,t-1)$ in definition \ref{prooj}.

    To show that they are actually a point of the inverse limit, we  need to prove  the tuple 
    $(\varphi_{\theta}^{D_i})$ is compatible(the same for $(\varphi_{\theta}^{C_i})$).
      If two representations in this tuple are separated by only one wall then they are compatible because the isomorphisms (A) and (B) will remain after we apply the deletion and contraction operation as defined above. Now the lemma
    \ref{compone} implies that all pairs in  
$(\varphi_{\theta}^{D_i})$ 
are compatible (the same for $(\varphi_{\theta}^{C_i})$) and it would be a point of the inverse limit.

    To prove that these maps are algebraic morphisms,  consider the commutative diagrams
\begin{center}
    \begin{tikzcd}
M(m,t) \arrow[r, ""] \arrow[d, ""'] & M(m,t-1) \arrow[d, ""] \\
\prod\limits_{\theta\in C(m,t)} \arrow[r, "\eta_i"]M^\theta & \prod\limits_{\theta\in C(m,t-1)} M^\theta
\end{tikzcd}

\end{center}
and 
    \begin{center}
    \begin{tikzcd}
M(m,t) \arrow[r, ""] \arrow[d, ""'] & M(m-1,t-1) \arrow[d, ""] \\
\prod\limits_{\theta\in C(m,t)} \arrow[r, "\gamma_i"]M^\theta & \prod\limits_{\theta\in C(m-1,t-1)} M^\theta
\end{tikzcd}

\end{center}

respect to deletion and contraction maps. Lemma \ref{map} implies that $\eta_i$ and $\gamma_i$ are algebraic morphism, since the vertical maps are closed embeddings, thus the deletion and contraction maps are morphism of algebraic varieties.
\end{proof}

\section{Proof of main results}
In this section we  use the notions and results of previous chapters to prove the statements of the introduction. We begin to prove combinatorial results. 

\subsection{Proof of Theorem \ref{theo4}}

We need an equivalent criterion for the compatibility condition with respect to one wall between representations.

\begin{remark}\label{compequiv}
Let point configurations $P_i$ and $P_j$ with parameters $m,t$ are  \emph{separated by the wall $W^l_I$} then  $P_i$ and $P_j$ satisfy the 
\emph{compatibility condition with respect to  $W^l_I$} if the following properties hold:

\vspace{3mm}

(1) 
 For every subset $J\subseteq I$ and natural number $s$ such that $1\leq s \leq  l$:

\begin{center}
    $r_{P_i}(J)\leq s
\iff 
 r_{P_j}(J\cup I^c)\leq s+(m-l) $

\end{center}

(2) For every subset $J\subseteq I^c$  and natural number  $s$ such that $l<s\leq m$: 

\begin{center}
$r_{P_j}(J)\leq s-l \iff r_{P_i}(J\cup I)\leq s$ 
\end{center}
\end{remark}

\begin{proof}
    We prove the equivalence between (1) in both side, the case (2) would be similar. It is clear that the relation in the definition \ref{compdefeq} implies the relation in the remark \ref{compequiv}. For the converse, notice that for every $J\subseteq I$, we have $r_{P_i}(J)\leq r_{P_i}(I)\leq l$, thus we	can put $s=r_{P_i}(J)$ in the remark \ref{compequiv} and this implies that 
		$r_{P_j}(J\cup I^c)\leq r_{P_i}(J)+(m-l)$. On the other hand we have $r_{P_j}(J\cup I^c)\leq m$ and 
	$r_{P_j}(J\cup I^c)-(m-l)\leq l$ thus we can put $s=r_{P_j}(J\cup I^c)-(m-l)$, now (1) in the remark \ref{compequiv} implies 
	$r_{P_i}(J)\leq r_{P_j}(J\cup I^c)-(m-l)$. These two inequalities implies (1) in the definition \ref{compdefeq}.

\end{proof}

We also need another lemma about face-fitting intersection to proceed:

\begin{lemma}\label{eqface}
    Let point configurations $P_i$ and $P_j$ with parameters $m,t$ are  separated by only one wall $W^l_I$, then if $m=2$ or $m=3$ the following conditions are equivalent:

\begin{itemize}
    \item 
$M_{P_i}\cap W^l_I=M_{P_j}\cap W^l_I$
    
    \item 
    $M_{P_i}$
    and
    $M_{P_j}$
    intersect face-fitting
\end{itemize}
    
\end{lemma}

\begin{proof}
    Assume 
$M_{P_i}\cap W^l_I=M_{P_j}\cap W^l_I$
then 
$M_{P_i}\cap M_{P_j}\subseteq M_{P_i}\cap W^l_I$. Now take 
$\theta\in M_{P_i}\cap W^l_I$
since
$M_{P_i}\cap W^l_I=M_{P_j}\cap W^l_I$
 so
 $\theta\in M_{P_i}\cap M_{P_j}$. We get 
 $M_{P_i}\cap M_{P_j}=M_{P_i}\cap W^l_I$. In the similar way we can prove 
$M_{P_i}\cap M_{P_j}=M_{P_j}\cap W^l_I$, so 
$M_{P_i}\cap M_{P_j}$ is a face of both.

Now consider the other side,
assume that
$M_{P_i}$
and
$M_{P_j}$
intersect face-fitting and we want to prove that 
$M_{P_i}\cap W^l_I=M_{P_j}\cap W^l_I$. If this is not the case, we can assume there is a weight
$\theta\in M_{P_i}\cap W^{l}_{I}$
such that
$\theta\notin M_{P_j}$, so there is a wall
$W^c_S$
for $S\subseteq \left\{1,2,...,t\right\}$
  and  $c=1$ or $c=2$ such that 
$M_{P_j}\subseteq W^{\leq c}_S$
  but
  $\theta \in W^{>c}_S$. Thus 
$\theta \in M_{P_i}\cap W^{>c}_{S}$
   and so 
   $M_{P_i}\cap W^{>c}_{S}\neq \emptyset$. In the other side $M_{P_i}$ is not a subset of $W^{\geq c}_S$ because otherwise $M_{P_i}$
and
$M_{P_j}$
  will be separated by two walls. Thus
$M_{P_i}\cap W^{<c}_{S}\neq \emptyset$. This means
$M_{P_j}$ lies in one side of
the wall
$W^{c}_{S}$
 but this wall goes through the polytope
 $M_{P_i}$. So 
$M_{P_i}$
 and
 $M_{P_j}$
does not intersect face-fitting.

\end{proof}

Now we go through the proof of Theorem \ref{theo4}. The case $m=2$ is trivial and we leave it to the reader.
Take $m=3$, since $1\leq l<3$, $l=1$ or $l=2$,  we investigate the case $l=1$ and the case $l=2$ will be obtained by symmetry.
First we prove one side of the Theorem.

 Let  $P_i$ and $P_j$ be configurations  separated by only one wall $W_I^l$
    and they
satisfy the compatibility condition \ref{compdefeq} with respect to $W^l_I$.
we want to prove  that $M_{P_i}$ and $M_{P_j}$ intersect face-fitting by lemma \ref{eqface} we will prove:

\begin{center}
    $M_{P_i}\cap W^l_I=M_{P_j}\cap W^l_I$
   
\end{center}

We use a proof by contradiction:

If these sets are not equal, we only have two cases:
\begin{itemize}

    \item 
\textbf{There is a weight
$\bm{\theta\in M_{P_i}\cap W^l_I}$ such that
$\bm{\theta\notin M_{P_j}}$:} This means that there is a wall $W^{c}_S$ for $c=1$ or $c=2$ and $S\subseteq\left\{1,2,...,t\right\}$  such that $\theta\in W^{> c}_{S}$
and $M_{P_j}\subseteq W^{\leq c}_{S}$. Assume $c=1$ then  either $S\subseteq I$ or $S\subseteq I^c$,
since there is only one separating wall between $M_{P_i}$ and $M_{P_j}$.
 If 
 $S\subseteq I$ then 
$M_{P_i}\cap W^1_{I}\subseteq W^{ 1}_{I}\subseteq W^{\leq 1}_{S}$ and  this is in contradiction with $\theta\in W^{> 1}_{S}$. If 
 $S\subseteq I^c$
 notice that 
 $M_{P_j}\subseteq W^{\leq 1}_{S}$
implies 
$r_{P_j}(S)\leq 1$ thus $r_{P_j}(S)=1$. Now the compatibility condition
\ref{compdefeq} (2) implies that $r_{P_i}(S\cup I)=2$. So 
  $M_{P_i}\subseteq W^{\leq 2}_{S\cup I}$ and as a result
   $M_{P_i}\cap W^{1}_{ I} \subseteq W^{\leq 2}_{S\cup I} \cap W^1_I\subseteq W^{\leq  1}_{S}$. Thus $\theta\in W^{\leq  1}_{S}$ and this is again a contradiction.
   Assume $c=2$, we have three cases: (1) $S\subseteq I$, (2)  $S\subseteq I^c$,  or (3) $S= J\cup K  $ with $J\subseteq I^c$ and $K\subseteq I$.
   The first two cases yield a contradiction through similar reasoning as above.
If 
$S= J\cup K  $ for $J\subseteq I^c$ and $K\subseteq I$
 then $M_{P_j}\subseteq W^{\leq 2}_{}$. This means
 $r_{P_j}(J\cup K)\leq 2$, in fact points corresponding to $J\cup K$ are lying on a line $L_1$. In the other side we had 
 $r_{P_j}(I^c)\leq 2$ and again this means 
  points corresponding to $I^c$ are lying on another line $L_2$. Since points corresponding to $I$ do not lie on $L_2$, the points corresponding to $J$ should lie on the intersection $L_1\cap L_2=\left\{pt\right\}$ and this implies $r_{P_j}(J)\leq 1$ and so $r_{P_j}(J)= 1$ . The  compatibility condition  
 \ref{compdefeq} (2) again  implies  $r_{P_i}(J\cup I) =2$ and 
 $M_{P_i}\subseteq W^{\leq 2}_{J\cup I}\subseteq W^{\leq 2}_{S}$
  thus 
  $\theta \in W^{\leq 2}_{S}$ which is a contradiction.

    \item 
\textbf{There is a weight
$\bm{\theta\in M_{P_j}\cap W^l_I}$ such that
$\bm{\theta\notin M_{P_i}}$:}
This means that there is a wall $W^{c}_S$ for $c=1$ or $c=2$ and $S\subseteq\left\{1,2,...,t\right\}$  such that $\theta\in W^{> c}_{S}$
and $M_{P_i}\subseteq W^{\leq c}_{S}$.
Assume $c=1$ then $ S\subseteq I$ or $S\subseteq I^c$. If $S\subseteq I$ this clearly yields a contradiction as above.
If 
$S\subseteq I^c$
then $M_{P_i}\subseteq W^{\leq 1}_{S}$
implies $r_{P_i}(S)\leq 1$ thus  $r_{P_i}(S\cup I)=2$, now the compatibility condition 
\ref{compdefeq} (2) implies $r_{P_j}(S)= 1$ and this implies
$M_{P_j}\subseteq W^{\leq 1}_{S}$
and as a result 
$\theta \in W^{\leq 1}_{S}$ which is a contradiction.
Assume $c=2$ then we have three cases: (1) $S\subseteq I$, (2)  $S\subseteq I^c$,  or (3) $S= J\cup K  $ with $J\subseteq I^c$ and $K\subseteq I$.
   The first two cases yield a contradiction through similar reasoning as above.
If 
$S= J\cup K  $ for  $J\subseteq I^c$ and $K\subseteq I$
notice that 
$M_{P_i}\subseteq W^{\leq 2}_{J\cup K}$
implies $r_{P_i}(J\cup K)\leq 2$ and since points indexed by $I$ and $K$ coincide in $P_i$ then  $r_{P_i}(J\cup K)=r_{P_i}(J\cup I)$ thus 
$r_{P_i}(J\cup I)\leq 2$,
again the compatibility condition 
\ref{compdefeq} (2) implies $r_{P_j}(J)\leq 1$,
thus 
$M_{P_j}\subseteq W^{\leq 1}_{J}$. So 
$M_{P_j}\cap W^1_{I}\subseteq W^{\leq 1}_{J}\cap W^1_{I}\subseteq W^{\leq 2}_{S}$ and $\theta\in W^{\leq 2}_{S}$ which is a contradiction.

\end{itemize}

Thus these two sets should be equal and the we  have proven
that 

\begin{center}
      $M_{P_i}\cap W^l_I=M_{P_j}\cap W^l_I$.
\end{center}

We start to prove the other side of Theorem, assume 
we have two  point configurations $P_i$ and $P_j$
 and they are separated by only one wall $W_I^l$ 
such that
$M_{P_i}$ and $M_{P_j}$ 
intersect face-fitting
so by lemma
\ref{eqface}
 we have
\begin{center}
      $M_{P_i}\cap W^l_I=M_{P_j}\cap W^l_I$.
\end{center}

we want to prove that $P_i$ and $P_j$ satisfy the compatibility condition \ref{compdefeq}. To prove this we prove an equivalent version \ref{compequiv}. We only need to check $l=1,s=2,m=3$. In fact   case (1) in \ref{compequiv} holds auotomatically, thus we should prove (2) i.e for every $J\subseteq I^c$:

\begin{center}
     $r_{P_j}(J)\leq 1 \iff r_{P_i}(J\cup I)\leq 2$.

\end{center}

First we prove that if $r_{P_j}(J)\leq 1$ then $r_{P_i}(J\cup I)\leq 2$ :


 If $r_{P_i}(J)\leq 1$ then 
 $r_{P_i}(J\cup I)\leq 2$
 by properties of rank function, lemma \ref{rank}. 

 Thus we can
 assume 
 $r_{P_i}(J)> 1$. 
  To prove
  $r_{P_i}(J\cup I)\leq 2$, we use a proof by contradiction. Assume  $r_{P_i}(J\cup I)> 2$, this means that in $P_i$ points of $J$ and $I$ do not lie on a line. Notice that in $P_i$ all points indexed by $I$ coincide, so they are on a point $p_I$. Let $L_1,...,L_n$  be distinct lines drawn from all points of $J$ to $p_I$,  the assumption $r_{P_i}(J\cup I)> 2$ implies $n\geq 2$. Notice that some of points of $J^c\cap I^c$  may lie on these lines and some of them may not, we can assume that such points lie on $L_1,L_2,...,L_k$ for $k\leq n$.   So the point configurations in $P_i$ are such as the picture below:

  
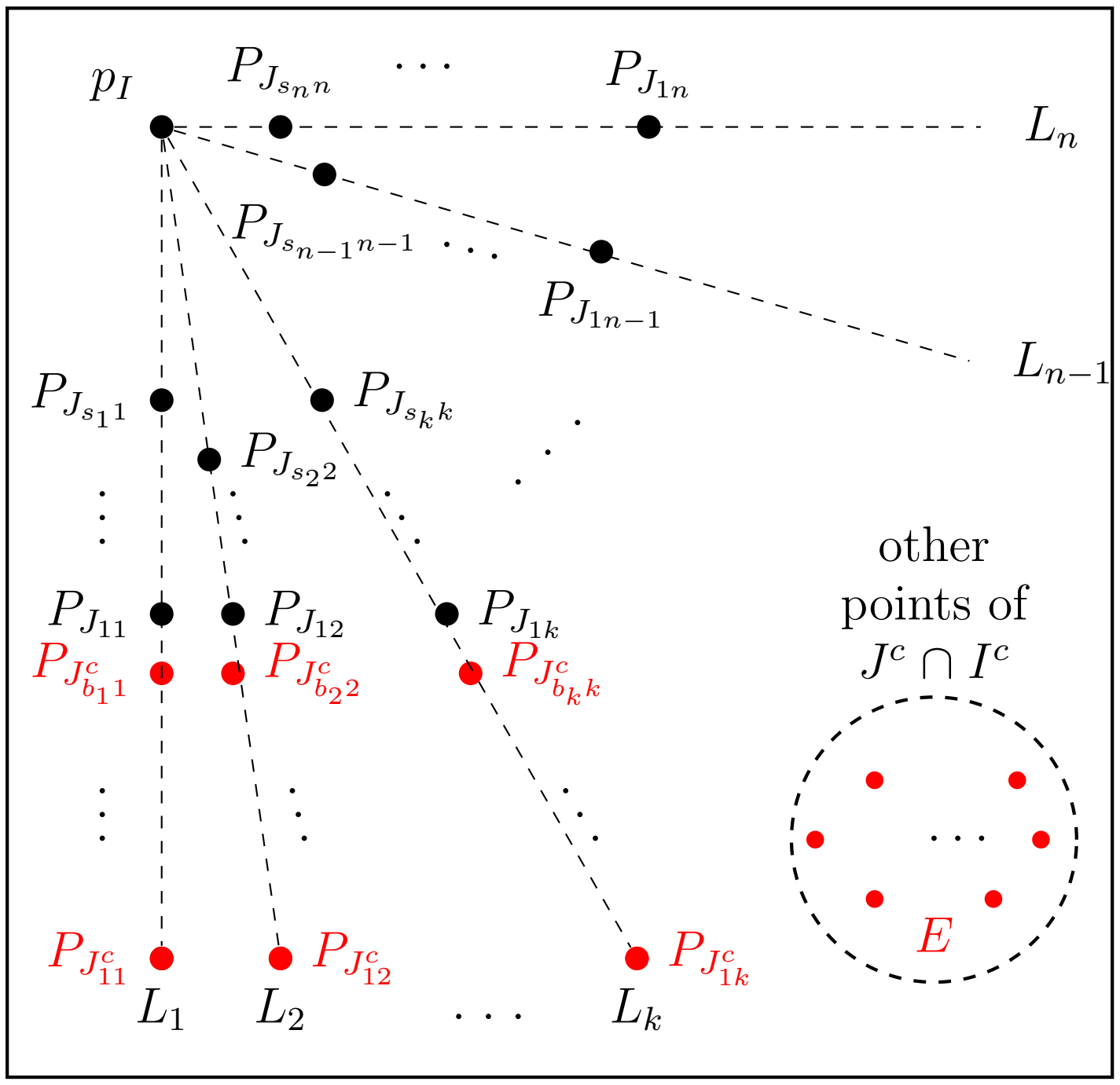
\begin{center}
  	\begin{tikzpicture}
  		\draw[thick] (-0.3,0) rectangle (9,9);
  		
  		\node[circle, fill, inner sep=2pt, label={above left:$p_I$}] (p) at (1,8) {};
  		
  			\node[circle, fill, inner sep=2pt, label={left:$\textcolor{red}{P_{J_{11}^{c}}}$}] (C) at (1,1) {}; 
  		
  			\node[circle, fill, inner sep=2pt, label={left:$P_{J_{11}}$}] (C) at (1,3.9) {}; 

  		\node[circle, fill=red, inner sep=2pt, label={left:$\textcolor{red}{P_{J_{b_11}^{c}}}$}] (C) at (1,3.4) {}; 

  		\node[circle, fill, inner sep=2pt, label={left:$P_{J_{s_11}}$}] (C) at (1,5.7) {}; 

  		\node at (0.5,2) {$\cdot$};
  				
  		\node at (0.5,2.2) {$\cdot$};	
  			
  		\node at (0.5,2.4) {$\cdot$};

  		\node at (0.5,4.5) {$\cdot$};
  
  		\node at (0.5,4.7) {$\cdot$};	
  		
  		\node at (0.5,4.9) {$\cdot$};

  		\node at (1.7,4.5) {$\cdot$};
  		
  		\node at (1.65,4.7) {$\cdot$};	
  		
  		\node at (1.6,4.9) {$\cdot$};

  		\node at (2.2,2) {$\cdot$};
  		
  		\node at (2.15,2.2) {$\cdot$};	
  		
  		\node at (2.1,2.4) {$\cdot$};

  		\node at (4.65,2) {$\cdot$};
  		
  		\node at (4.52,2.2) {$\cdot$};	
  		
  		\node at (4.4,2.4) {$\cdot$};

  		\node at (3.15,4.5) {$\cdot$};
  		
  		\node at (3.02,4.7) {$\cdot$};	
  		
  		\node at (2.9,4.9) {$\cdot$};

  		
  		\node at (3,8.5) {$\cdot$};
  		
  		\node at (3.2,8.5) {$\cdot$};	
  		
  		\node at (3.4,8.5) {$\cdot$};

%
%
%
%
%
%
%

  		
  		\node at (3.4,7) {$\cdot$};
  		
  		\node at (3.6,6.95) {$\cdot$};	
  		
  		\node at (3.8,6.9) {$\cdot$};
  		

  		\node[circle, fill, inner sep=2pt, label={right:$P_{J_{12}}$}] (C) at (1.6,3.9) {}; 

  		\node[circle, fill=red, inner sep=2pt, label={right:$\textcolor{red}{P_{J_{b_22}^{c}}}$}] (C) at (1.6,3.4) {}; 

  		\node[circle, fill=red, inner sep=2pt, label={right:$\textcolor{red}{P_{J_{12}^c}}$}] (B) at (2,1) {}; 

  		\node[circle, fill, inner sep=2pt, label={right:$P_{J_{s_22}}$}] (B) at (1.4,5.2) {}; 

%
%
  		
  			\node[circle, fill, inner sep=2pt, label={below:$P_{J_{1n-1}}$}] (D) at (4.7,6.95) {}; 

  		\node[circle, fill, inner sep=2pt, label={below:$P_{J_{s_{n-1}n-1}}$}] (D) at (2.37,7.6) {}; 
%
%
%
%
  		
%
%
%

  		\node[circle, fill, inner sep=2pt, label={above:$P_{J_{s_nn}}$}] (A) at (2,8) {}; 

  		\node[circle, fill, inner sep=2pt, label={above:$P_{J_{1n}}$}] (A) at (5.1,8) {}; 

  		\node[circle, fill, inner sep=2pt, label={right:$P_{J_{1{k}}}$}] (A) at (3.4,3.9) {}; 

  		\node[circle, fill=red, inner sep=2pt, label={right:$\textcolor{red}{P_{J^c_{b_{k}k}}}$}] (A) at (3.6,3.4) {}; 

  		\node[circle, fill, inner sep=2pt, label={right:$P_{J_{s_{k}k}}$}] (A) at (2.35,5.7) {}; 
  		
  			\node at (4,5) {$\cdot$};

  		\node at (4.5,5.5) {$\cdot$};

  		\node at (4.25,5.25) {$\cdot$};
  		\node[circle, fill=red, inner sep=2pt, label={right:$\textcolor{red}{P_{J^c_{1k}}}$}] (E) at (5,1) {}; 

  		\node[circle, fill=red, inner sep=2pt, label={below:$L_k$}] (E) at (5,1) {}; 

  		\node[circle, inner sep=2pt, label={right:$L_n$}] (A) at (8,8) {}; 
  	
  		\node[circle, fill=red, inner sep=2pt, label={below:$L_2$}] (B) at (2,1) {}; 
  		\node[circle, fill=red, inner sep=2pt, label={below:$L_1$}] (C) at (1,1) {}; 
  		\node[circle, inner sep=2pt, label={right:$L_{n-1}$}] (D) at (7.9,6) {}; 
  		
  		\draw[dashed] (p) -- (A);
  		\draw[dashed] (p) -- (B);
  		\draw[dashed] (p) -- (C);
  		\draw[dashed] (p) -- (D);
  		\draw[dashed] (p) -- (E);

  		\node at (3.5,0.5) {$\cdot$};

  		\node at (4,0.5) {$\cdot$};

  		\node at (3.75,0.5) {$\cdot$};

  		\draw[dashed, thick] (7.5,2) circle (1.2cm);
  		
  		\node[align=center,text width=2cm] at (7.5,4) {other points of $J^c\cap I^c$};
  		
  		\node[circle,fill=red, inner sep=1.5pt] (D) at (6.5,2) {}; 

  		\node[circle,fill=red, inner sep=1.5pt] (D) at (7,1.5) {}; 

  		\node[circle,fill=red, inner sep=1.5pt] (D) at (7,2.5) {}; 

  		\node at (7.5,2) {$\cdot$};

  		\node at (7.7,2) {$\cdot$};

  		\node at (7.9,2) {$\cdot$};

  		\node[circle,fill=red, inner sep=1.5pt] (D) at (8.2,2.5) {}; 

  		\node[circle,fill=red, inner sep=1.5pt] (D) at (8.4,2) {}; 

  		\node[circle,fill=red, inner sep=1.5pt] (D) at (8,1.5) {}; 

  		\node[align=center,text width=2cm] at (7.5,1.2) {$\textcolor{red}{E}$};

  	\end{tikzpicture}
  	
  \end{center}

  In this picture   we have $J= J_1\cup J_2\cup ...\cup J_n$ such that $J_i=$ $J_{1i}\cup J_{2i}\cup ... \cup J_{s_ii}$
  and all points indexed by $J_{li}$ coincide for $1 \leq l\leq s_i$ where $s_i$ is a natural number. In a similar way we have $J^c\cap I^c= J^c_{1}\cup J^c_{2}\cup ...\cup J^c_{k}\cup E$ such that  $J^c_i=$ $J^c_{1i}\cup J^c_{2i}\cup ... \cup J^c_{b_ii}$ and all points indexed by $J^c_{li}$ coincide for $1 \leq l\leq b_i$ where $b_i$ is a natural number. In fact points of $J^c\cap I^c$ indexed by the subset $E\subseteq \left\{1,2,...,t\right\}$ do not lie on the lines $L_1,...L_n$.
 Note that points indexed by $I$ and $J_i$ and $J^c_i$ are on a line and those points indexed by $J^c\cap I^c$ are drawn by red color.  Now our aim is to introduce a weight $\theta=(\theta_1,\theta_2,...,\theta_t)$ such that $\theta_{I}=1$ and $P_i$ is $\theta$-semistable but $P_j$ is not $\theta$-semistable, in this way we show that there is a weight inside the wall $W^{1}_{I}$  lying on the $M_{P_i}$ which is not on the $M_{P_j}$ and this contradicts the assumption.
 
 We consider three cases:
 \begin{enumerate}
 	\item If there is no point indexed by $J^c\cap I^c$ on the lines $L_1,...,L_k$, i.e $J_i^c=\emptyset$ for $1\leq i \leq k$ and $J^c\cap I^c=E$ then  for sufficiently  small  $\epsilon$  and $j=1,...,t$ we put:

 	\[ 
 	\theta_j = 
 	\begin{cases}
 		
 		\frac{1+\epsilon}{n}& j=J_{1i},1\leq i\leq n  \\
 		0 & j=J_{li},1\leq i\leq n,2\leq l\leq s_i \\
 		\frac{1-\epsilon}{|E|} & j\in E \\
 			\frac{1}{|I|} & j\in I 
 		
 	\end{cases}
 	\]

 	\item 
 	If there are some points of $J^c\cap I^c$
 	on lines $L_1,...,L_k$ but $k=1$, 
 	then we consider two cases, either $|E|\geq 1$ or $E=\emptyset$. If $|E|\geq 1$ then for sufficiently small  $\epsilon$  and $j=1,...,t$ we put:
 	
 	\[
 	\theta_j = 
 	\begin{cases}

 		0& j=J_{i1}^c,1\leq i\leq b_1  \\

 		\frac{1+\epsilon}{n}& j=J_{1i},1\leq i\leq n  \\
 		0 & j=J_{li},1\leq i\leq n,2\leq l\leq s_i \\
 		\frac{1-\epsilon}{|E|} & j\in E \\
 			\frac{1}{|I|} & j\in I 
 		
 	\end{cases}
 	\]

 but if $E=\emptyset$
 we need again to consider two cases, if $n\geq 3$ we put

 \[
 \theta_j = 
 \begin{cases}

 	\frac{1-\epsilon}{b_1} & j=J_{i1}^c,1\leq i\leq b_1  \\
 		0& j=J_{i1},1\leq i\leq s_1  \\
 	
 	\frac{1+\epsilon}{n-1}& j=J_{1i},2\leq i\leq n  \\
 	0 & j=J_{li},2\leq i\leq n,2\leq l\leq s_i \\
 	\frac{1}{|I|} & j\in I \\
 
 \end{cases}
 \]
 
 but if 
 $E=\emptyset$
 and $n=2$ then for $\epsilon=1/2$ we put

 \[
 \theta_j = 
 \begin{cases}

 	\epsilon & j=J_{11}  \\
 	0& j=J_{i1},2\leq i\leq s_1  \\
 	
 	1-\epsilon& j=J_{11}^c  \\
 	0 & j=J_{l1}^c,2\leq l\leq b_1 \\
 	 	1 & j=J_{12} \\
 		0 & j=J_{l2},2\leq l\leq s_2 \\
 	\frac{1}{|I|} & j\in I \\
 	
 \end{cases}
 \]

 \item 
 If there are some points of $J^c\cap I^c$
 on lines $L_1,...,L_k$ and $k\geq 2$
 then for sufficiently small $\epsilon$  and $j=1,...,t$ we put:
 
 \[
 \theta_j = 
 \begin{cases}

 	\frac{1+\epsilon}{n}& j=J_{1i}, 1\leq i\leq n  \\
 	0& j=J_{li},1\leq i\leq n, 2\leq l\leq s_i  \\
 		\frac{1-\epsilon}{k} & j=J_{1i}^c, 1\leq i\leq k\\
 			0& j=J_{li}^c,1\leq i\leq k, 2\leq l\leq b_i  \\
 	0 & j\in E \\
 	\frac{1}{|I|} & j\in I 
 	
 \end{cases}
 \]

 \end{enumerate}
 
 We claim that $P_i$ is $\theta$-semistable in all of cases above and $\theta_I=1$. This means $\theta\in M_{P_i}\cap W^{1}_{I}$. To show this  we  should prove: 
 
 \begin{itemize}
 	\item (A) : 
 	$\theta_I=1$  
 	\item (B) :
 $\theta_J=1+\epsilon$ 
 	\item (C) :
 	$\theta_{J^c\cap I^c}=1-\epsilon$
 		\item (D) : 
 	$\theta_{J_{li}}\leq 1$ for $1\leq i \leq n$, $1\leq l \leq s_i$
 	\item (E) : 
 	$\theta_{J_{li}^c}\leq 1$ for $1\leq i \leq k$, $1\leq l \leq b_i$
 	\item (F) :
 	 $\theta_I+\theta_{J_i}+\theta_{J_i^c}\leq 2$  for $1 \leq i \leq k$
 	\item (G) :
 	$\theta_I+\theta_{J_i}\leq 2$ for $1 \leq i \leq n$
 
 \end{itemize}

 It is very easy to check that properties (A),...,(E) are satisfied in each cases, for example  for (A) in all of them we have: $\theta_I=\sum\limits_{i\in I} \theta_{i}= |I|\times \frac{1}{|I|}=1$. 
  The condition (F) should be checked for (2) and (3). We check (F) for (2) only for the weight introduced for the case when $E=\emptyset$ and $n\geq 3$ and others would be similar. For this case we have:
  
  \begin{center}

  	$\theta_I+\theta_{J_1}+\theta_{J_1^c}=1+0+b_1\times\frac{1-\epsilon}{b_1}= 1+1-\epsilon= 2-\epsilon\leq 2$.
  \end{center}

    For the weight  introduced in the (3), fix $1 \leq i \leq k$. Since we have $n\geq 2$ and $k\geq 2$ then: 
  \begin{center}

   $\theta_I+\theta_{J_i}+\theta_{J_i^c}=1+\frac{1+\epsilon}{n}+\frac{1-\epsilon}{k}\leq 1+\frac{1+\epsilon}{2}+\frac{1-\epsilon}{2}= 2$.
    \end{center}
  We should also check the condition (G), the case (1) and  (3) and also (2) for $|E|\geq 1$ are clear since we have $n\geq 2$ and thus for $1 \leq i \leq n$:
  \begin{center}
  	 	$\theta_I+\theta_{J_i}=1+\frac{1+\epsilon}{n}\leq 1+\frac{1+\epsilon}{2}\leq  2$ 
  	
  \end{center} 
 The case (2) and $n=2$ is also very clear. For the case (2) when 
 $E=\emptyset$ and $n\geq 3$:

   \begin{center}
 	$\theta_I+\theta_{J_i}=1+\frac{1+\epsilon}{n-1}\leq 1+\frac{1+\epsilon}{2}\leq  2$. 
 	
 \end{center}

 Now notice that in all of these cases we found a weight $\theta=(\theta_1,\theta_2,...,\theta_t)$ that 
  $\theta_J=1+\epsilon$ i.e  $\theta_J>1$ but in $P_j$ we have  
  $r_{P_j}(J)\leq 1$, this means that $P_j$ is not $\theta$-semistable and $\theta \notin M_{P_{j}}$, thus  we get a contradiction with the assumption
   $M_{P_i}\cap W^l_I=M_{P_j}\cap W^l_I$.
Proof of one side of the compatibility property is now complete.

  Now we start to prove the other side, i.e we should prove if  
 $ r_{P_i}(J\cup I)\leq 2$ then 
 $r_{P_j}(J)\leq 1$. Again we use a proof by contradiction. Assume 
 $r_{P_j}(J)> 1$, this implies 
 the point configuration $P_j$
 would be such as picture below for
 $J=J_1\cup ...\cup J_n$ and $n\geq 2$.

  
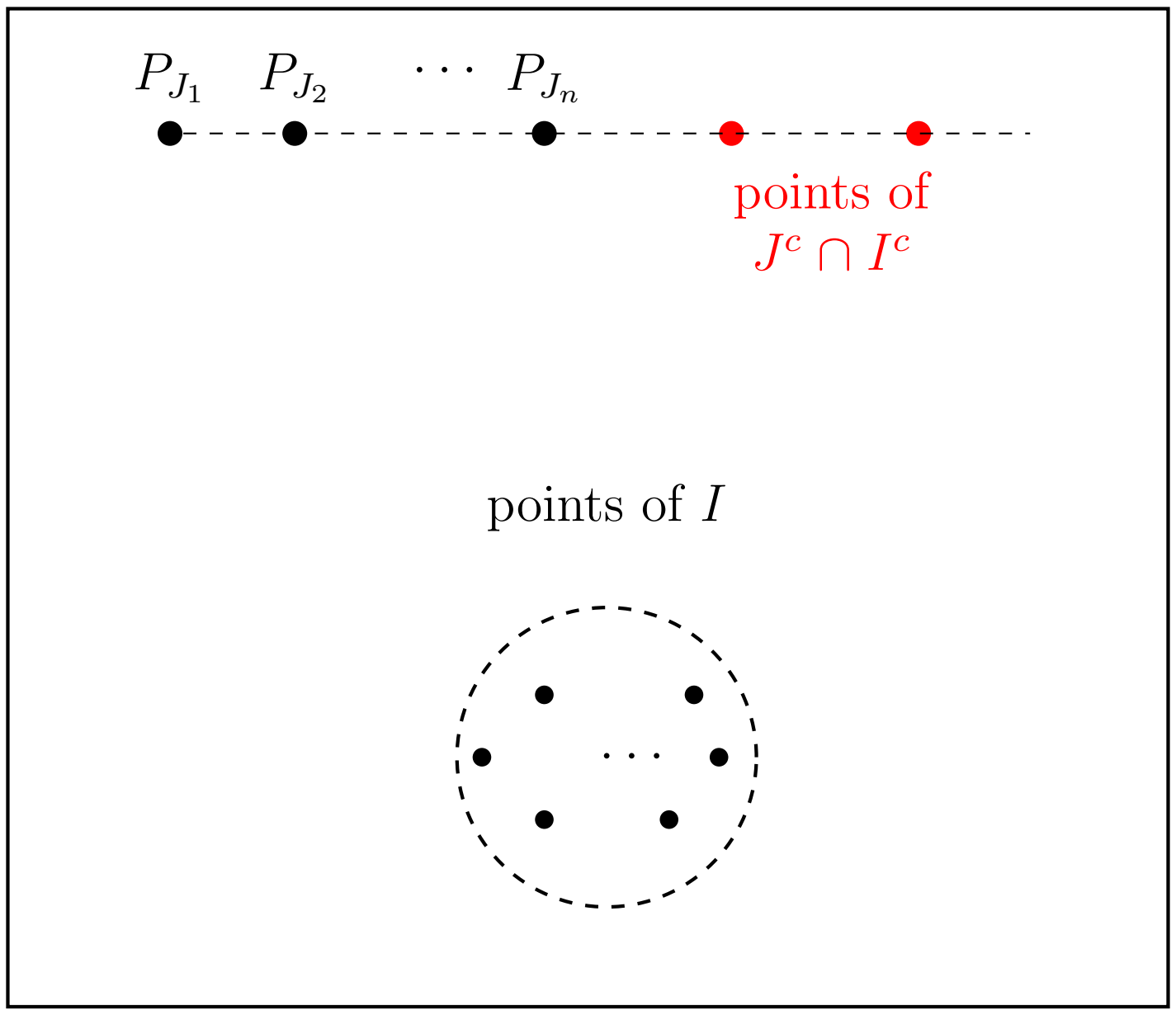
\begin{center}
  	\begin{tikzpicture}
  		\draw[thick] (-0.3,1) rectangle (9,9);
  		
  		\node[circle, fill, inner sep=2pt, label={above :$P_{J_1}$}] (p) at (1,8) {};

  		\node[circle, fill, inner sep=2pt, label={above:$P_{J_{2}}$}] (A) at (2,8) {}; 

  		\node[circle, fill, inner sep=2pt, label={above:$P_{J_{n}}$}] (A) at (4,8) {}; 

  		\node[circle, fill=red, inner sep=2pt, label={above:}] (A) at (5.5,8) {}; 

  		\node[circle, fill=red, inner sep=2pt, label={above:}] (A) at (7,8) {}; 

  		\node[text=red,align=center,text width=2cm] at (6.3,7.3) { points of $J^c\cap I^c$};

  		
  		\node at (3,8.5) {$\cdot$};
  		
  		\node at (3.2,8.5) {$\cdot$};	
  		
  		\node at (3.4,8.5) {$\cdot$};

  		\node[circle, inner sep=2pt, label={right:}] (A) at (8,8) {}; 

  		\draw[dashed] (p) -- (A);

  		\draw[dashed, thick] (4.5,3) circle (1.2cm);
  		
  		\node[align=center,text width=2cm] at (4.5,5) { points of $I$};

        
  		\node[circle,fill, inner sep=1.5pt] (D) at (3.5,3) {}; 

  		\node[circle,fill, inner sep=1.5pt] (D) at (4,2.5) {}; 

  		\node[circle,fill, inner sep=1.5pt] (D) at (4,3.5) {}; 

  		\node at (4.5,3) {$\cdot$};

  		\node at (4.7,3) {$\cdot$};

  		\node at (4.9,3) {$\cdot$};

  		\node[circle,fill, inner sep=1.5pt] (D) at (5.2,3.5) {}; 

  		\node[circle,fill, inner sep=1.5pt] (D) at (5.4,3) {}; 

  		\node[circle,fill, inner sep=1.5pt] (D) at (5,2.5) {}; 

  	\end{tikzpicture}
  	
  \end{center}

 We put 
 
 \[
 \theta_j = 
 \begin{cases}

 	\frac{1+\epsilon}{n}& j=J_{i},1\leq i\leq n  \\
 	\frac{1-\epsilon}{|J^c\cap I^c|} & j\in J^c\cap I^c  \\
 	\frac{1}{|I|} & j\in I 
 	
 \end{cases}
 \]
 It should be mentioned that  in $P_j$ all points indexed by $I^c$ are on a line, with this fact it would be easy to check that $P_j$ is $\theta$- semistable  and $\theta_I=1$ so 
 $\theta \in M_{P_j}\cap W^1_I$.
 But $P_i$ is not $\theta$-semistable since $\theta_{J\cup I}>2$ and 
  $r_{P_I}(J\cup I)\leq 2$ so $\theta \notin M_{P_i}$. 
  
  This is a contradiction with the assumption 
  $M_{P_i}\cap W^l_I=M_{P_j}\cap W^l_I$.
  Now proof of the both side of the Theorem  \ref{theo4} is complete.

  \subsection{Proof of Theorem \ref{facefit}}

We first need to state a lemma:

\begin{lemma}\label{sevwall}
    Let  $m=2$ or $m=3$ and
$(M_{P_i})_{i=1}^q $ is a collection of matroid polytopes such that 
    $\bigcup\limits_{i} M_{P_i}=\Delta(m,t)$
and that their interior does not have  a nonempty  intersection.
Assume that any pair of polytopes in this collection separated by a single wall intersect in a face-fitting manner. Then, this collection is a matroid decomposition.

\end{lemma}

\begin{proof}

	This lemma is proven in the only theorem of paper 
	\cite{gruber1989facet} in a more generality for arbitrary polytopes.

\end{proof}

Now we can easily see that if 
 $(P_i)_{i=1}^q\in M(m,t) $, 
 then the matroid polytopes 
$(M_{P_i})_{i=1}^q $
 satisfy the conditions of the lemma 
\ref{sevwall} by Theorem \ref{theo4}
 and thus they form a matroid decomposition for the hypersimplex
 $\Delta(m,t)$
  if $m=2$  or $m=3$.

 \subsection{Proof of Theorem \ref{theo7}}
 
 We will need the lemma below during our proof:
 
 \begin{lemma}\label{allg}
 	If $X,Y,Z$ are three algebraic varieties not necessarily irreducible and there are maps $f,g,h$ which commutes the diagram below, 
 	If $g$ is a closed embedding and $h$ is a separated morphism, then $f$ is also a closed embedding. 
 	
 	\[
 	\begin{tikzcd}
 		X\arrow[r,"f"]\arrow[dr, swap,"g"] & Y\arrow[d,"h"]\\ & Z
 	\end{tikzcd}
 	\]

 \end{lemma}

 \begin{proof}
 	The proof can be found in algebraic geometry books such as 
 	Lemma 3.15 in \cite{Liu}. 
 \end{proof}

As stated in the introduction, there are  
 natural algebraic morphisms 
\begin{center}
    $X(m,t) \longrightarrow M^\theta$
\end{center}
for each GIT quotient $M^\theta$.
 Assume
 $Z=\sum\limits_{i=1}^q  Z_{i}$ is an element of $X(m,t)$ and $\theta\in\Delta(m,t)$. By proposition \ref{theo6}, $Z_i$ is $\overline{PGL(m).P_i}$ where $P_i$ is a point configuration, and   matroid polytopes
$M_{P_i}$
form a matroid decomposition of the hypersimplex 
$\Delta(m,t)$. Thus, there is one index $i_0$ such that $\theta\in M_{P_{i_0}}$, which means $P_{i_0}$ is semistable with respect to $\theta$ as a result of  lemma \ref{stabil}. By the results of \cite{King}, the orbit closure $Z_{i_0}$ is also stable with respect to $\theta$. On the other side, Proposition \ref{gitprop}, implies the map which sends 
$Z=\sum\limits_{i=1}^q Z_{i}$
to $Z_{i_0}$ is a well defined  algebraic morphism between algebraic varieties. All of these morphisms coincide on the open part $U(m,t)$, thus properties of compatibility hold automatically, and we get an algebraic morphism

\begin{center}
    $X(m,t)\longrightarrow M(m,t)$
\end{center}
which sends 
$Z=\sum \limits_{i=1}^qZ_{i}\in X(m,t)$ to $(P_i)_{i=1}^q\in M(m,t)$. It is also clear that this morphism is identity on the open part $U(m,t)$ because if $Z=Z_1\in U(m,t)\subset X(m,t)$ then $M_{P_1}=\Delta(m,t)$ and $Z$ is semistable with respect to all weights in $\Delta(m,t) $. Therefore, the maps 
  $X(m,t) \longrightarrow M^\theta$ are identity on $U(m,t)$ and by properties of compatibility,  the morphism
  $X(m,t)\longrightarrow M(m,t)$
  is also identity on $U(m,t)$. Thus this morphism is also birational onto its image.
 We only need to prove that this morphism is  a closed embedding. 
Using the isomorphism \ref{iso}, we can work with the Kapranov's Chow quotient  
$G(m,t)//H$
instead of the corresponding point configuration one, where $H=((\mathbb{C}^*)^t/\mathbb{C}^*)$. The group $H$  acts on the $\binom{t}{m}$-1 dimensional projective space $\mathbb{P}(\bigwedge\limits^m \mathbb{C}^t)$ in the following way: 
\begin{center}
    \[
H \times \mathbb{P}(\bigwedge\limits^m \mathbb{C}^t) \longrightarrow \mathbb{P}(\bigwedge\limits^m \mathbb{C}^t)
\]

\[
(c_{1}, \ldots, c_{t}),\ (a_{i_1,...,i_m})
\longmapsto
(c_{i_1}\cdot \cdot \cdot c_{i_m}\cdot a_{i_1,...,i_m})
\]
\end{center}

where $c=(c_1,...,c_t) \in H$ and $a=(a_{i_1,...,i_m})\in P(\bigwedge\limits^m \mathbb{C}^t)$. In fact, by the
 Plucker embedding
one gets the closed embedding 
$\varphi:G(m,t)\longrightarrow \mathbb{P}(\bigwedge\limits^m \mathbb{C}^t)$. In \cite[Proposition 1.2.10]{Kap1} Kapranov proved  that there is a closed embedding of  Chow quotients
$\gamma:X(m,t)=G(m,t)//H\longrightarrow \mathbb{P}(\bigwedge\limits^m \mathbb{C}^t)//H$
. We can also define the inverse limit for the action 
$\mathbb{P}(\bigwedge\limits^m \mathbb{C}^t)/H$
, and we denote this space  by $Y$. The parameter space for linearizations for this action is again the hypersimplex $\Delta(m,t)$.
However, the GIT chamber decomposition for this action
is a refinement of the chamber decomposition given by
the walls $W_I^\ell$ for $1\leq \ell<m$.

\begin{proposition}\label{compat}
	If $P_i$ and $P_j$ are two   point configurations with parameters $m,t$ that are compatible as a point of the inverse limit $M(m,t)$, then $\varphi(P_i)$ and $\varphi(P_j)$ are also compatible in the corresponding inverse limit, i.e $Y$.
\end{proposition}

\begin{proof}
	First we show, if a point configuration $P$ is $\theta$-semistable for $\theta=(\theta_1,...,\theta_t)\in \Delta(m,t)$ then $\varphi(P)$ is also $\theta$-semistable. To determine the stability condition for points in $\mathbb{P}^N$, we use Hilbert–Mumford Criterion for ample linearisations in \cite{Mumford} and \cite{Hoskins}. The idea of proof is the similar to proof of \cite[Theorem 9.2]{Dolgachev}. Let $\lambda: C^*\to H$ be a one parameter subgroup such that $\lambda(s)=(s^{z_1},...,s^{z_t})$ for  $z=(z_1,...,z_t)\in \mathbb{Z}^t$ and $x=\sum\limits_{i_1,...,i_m}^N x_{i_1,...,i_m} e_{i_1,...,i_m}\in P^N$. We should consider lift of $x$ to $\tilde{x}$ in $A^{N+1}$,  then the action 
	\begin{center}
	
	$\lambda(s).\tilde{x}=\sum\limits_{i_1,...,i_m} s^{<z,e_{i_1,...,i_m}>-<z,\theta>}  x_{i_1,...,i_m} e_{i_1,...,i_m}$

\end{center}

implies the Hilbert-Mumford weight of $x$ at $\lambda$ is 

\begin{center}
	 $\mu^\theta(x,\lambda)=-min\left\{ <z,e_{i_1,...,i_m}>-<z,\theta>:(i_1,...,i_m)\in \beta(x)\right\}$
\end{center}

where
\begin{center}

$\beta(x)=\left\{(i_1,...,i_m):x_{i_1,...,i_m}\neq 0\right\}$
	
\end{center}

Thus the point $x\in P^N$ is $\theta$-semistable if and only if
\begin{center}
	$<z,\theta>$ $\leq$ $max\left\{ <z,e_{i_1,...,i_m}>:(i_1,...,i_m)\in \beta(x)\right\}$
	
\end{center} 
for all integer vectors $z\in \mathbb{Z}^t$. Using hyperplane separation Theorem in convex geometry we can say $x\in P^N$ is $\theta$-semistable if and only if $\theta\in conv\left\{e_I:I\in\beta(x)\right\}$. Now notice that 
the  point configuration $P$ is $\theta$-semistable implies $\theta\in M_P=conv\left\{e_I:I\in\beta(P)\right\}$ and $\beta(P)=\beta(\varphi(P))$. Thus $\varphi(P)$ is also $\theta$-semistable. It remains to  show that 
$\varphi(P_i)$ and $\varphi(P_j)$ have the same image in the moduli of $\tau$-semistable representations, where $\tau$ lies on the intersection of chambers related to $P_i$ and $P_j$. If $P_i$ and $P_j$ are separated by only one wall $W^{l}_I$, then  using the lemma 
\ref{general}, the configurations can have matrix representations of the form
$X_i$ and $X_j$ respectively at stated in the lemma.
Put the one parameter subgroup
$\lambda(s)=(\lambda_1(s),...,\lambda_t(s))$  where 

\[ 
\lambda_k(s) = 
\begin{cases}
	
	s^{-1}& k\in I   \\
	1 & \text{otherwise}  \\
\end{cases}
\]
 we can see
\begin{center}
	
	$\lim\limits_{s\to 0}\lambda(s)\cdot\varphi(P_i)$
	$=$ $\lim\limits_{s\to 0} \lambda(s)^{-1}\cdot\varphi(P_j)$.
	
\end{center}
Denote the value of the limit above by $q$ , then 
  $q\in \overline{H.\varphi(P_i)}\cap \overline{H.\varphi(P_j)}$  and $q$ is also semistable with respect to every weight  $\tau\in M_{P_i}\cap M_{P_j}$ because
  \begin{center}
   $conv\left\{e_I:I\in\beta(q)\right\}=M_{P_i}\cap W_I^l=M_{P_j}\cap W_I^l$.
\end{center}
   So $\varphi(P_i)$ and $\varphi(P_j)$
   are compatible as a point of the inverse limit $Y$. Now  the same argument as in the proof of Lemma
   \ref{compone} implies that they are compatible  even if $P_i$ and $P_j$ are separated by more walls.
\end{proof}

\begin{remark}
	Our initial choice of a one-parameter subgroup was very
	similar to the one presented in the proof of
	Proposition~\ref{compat}.
	More precisely, we defined $\lambda$ by
	\[
	\lambda_k(s)=
	\begin{cases}
		s^{-1} &  k\in T,\\
		1 & \text{otherwise},
	\end{cases}
	\]
	where $T\subseteq\{1,2,\ldots,t\}$ is the index set of
	$m$ common points in general position in both $P_i$
	and $P_j$, whose existence follows from
	Lemma~\ref{general}.
	
	However, we realized that, with this choice of $\lambda$,
	the corresponding limit point need not be
	$\tau$-semistable for every weight
	$\tau\in M_{P_i}\cap M_{P_j}$.
	We then used ChatGPT Astra to help us find the
	corrected one-parameter subgroup appearing at the end
	of the proof of Proposition~\ref{compat}.
\end{remark}

\begin{lemma}\label{general}
Let the point configurations $P_i$ and $P_j$ with parameters $m,t$ are  separated by only one wall $W^l_I$, where 
$1\leq l<m$, and they are compatible as a point of the inverse limit $M(m,t)$.
 With the columns ordered according to
$I,I^c$, the configurations then admit matrix representatives of the form
\[
X_i=\begin{pmatrix}A&B\\0&D\end{pmatrix},
\qquad
X_j=\begin{pmatrix}A&0\\C&D\end{pmatrix},
\]
where $A$ has $l$ rows, $D$ has $m-l$ rows and both have full row rank.
\end{lemma}

\begin{proof}

	Let $M$ and $N$ be the quiver representations corresponding to
	$P_i$ and $P_j$, respectively. By Proposition
	\ref{cc}
	, the two
	identities in Definition
	\ref{compdefeq}
	 hold. Taking $J=\varnothing$ in
	these identities yields
	\[
	r_{P_i}(I)=l,\qquad r_{P_j}(I^c)=m-l.
	\]
	
	Choose a basis  of $M$ whose first $l$
	vectors form a basis of the span of the columns indexed by $I$.
	Similarly, choose a basis  of $N$ whose last
	$m-l$ vectors form a basis of the span of the columns indexed
	by $I^c$. Ordering the columns according to $I,I^c$, we obtain
	\[
	X_i=\begin{pmatrix}A&B\\0&D\end{pmatrix},
	\qquad
	X_j'=\begin{pmatrix}A'&0\\C'&D'\end{pmatrix}.
	\]
	By construction, $A$ has rank $l$. Since the columns of $X_i$
	span $\mathbb C^m$, their images modulo the span of the first
	$l$ basis vectors span the quotient. Hence, $D$ has rank $m-l$.
	In the notation preceding Proposition \ref{cc}, the matrices $A$ and
	$D$ represent $M_1$ and $M/M_1$, respectively, whereas $A'$ and
	$D'$ represent $N/N_1$ and $N_1$, respectively. Again by compatibility,
	relations \textup{(A)} and \textup{(B)}  in  proposition \ref{cc}, give isomorphisms of
	quiver representations
	\[
	M_1\cong N/N_1,\qquad N_1\cong M/M_1.
	\]
	Thus we have
	$A\cong A^\prime$ and $D\cong D^\prime$.

\end{proof}

  The proposition \ref{compat} above, induces a morphism:
  
  \begin{center}
      $\eta:M(m,t)\longrightarrow Y$.
  \end{center}
  
Thus, we have a commutative diagram:
 
 \begin{center}

 	\begin{tikzcd}[
 		row sep=2cm,
 		column sep=2cm,
 		arrows={thick}
 		]
 		X(m,t) \arrow[r,"f"] \arrow[d,"\gamma"] & M(m,t) \arrow[d,"\eta"] \\
 		\mathbb{P}(\bigwedge\limits^m \mathbb{C}^t)//H \arrow[r,"g"] & Y
 	\end{tikzcd}
 	
 \end{center}
 
 By \cite[corollary 4.3]{kap2} the map   $g$ is a closed embedding. Thus, $g\circ \gamma$ is a closed embedding, the lemma
 \ref{allg}  implies that $f$ is also a closed embedding.

 \subsection{Proof of Theorem \ref{theo3}}

 First we prove that the Chow quotient $X(3,9)$  and the inverse limit $M(3,9)$ are not isomorphic. By the proof of proposition 3.6 in \cite{kap2}  the decomposition of $\Delta(m,t)$ coming from a cycle in 
 $\mathbb{P}(\bigwedge\limits^m \mathbb{C}^t)//H$
 is regular. 	Thus the embedding $\gamma$ says each matroid decomposition coming from a cycle in  $X(m,t)$ is regular.
 If $m=3, t=9$ by corollary  4.4 in \cite{kap2} the map   $g$  above, is not an isomorphism and there is a nonregular matroid decomposition for $\Delta(3,9)$ by figure 
 3 in the 
\cite{Tropical}, we bring  the linear matroids involved in the decomposition, in the picture below:

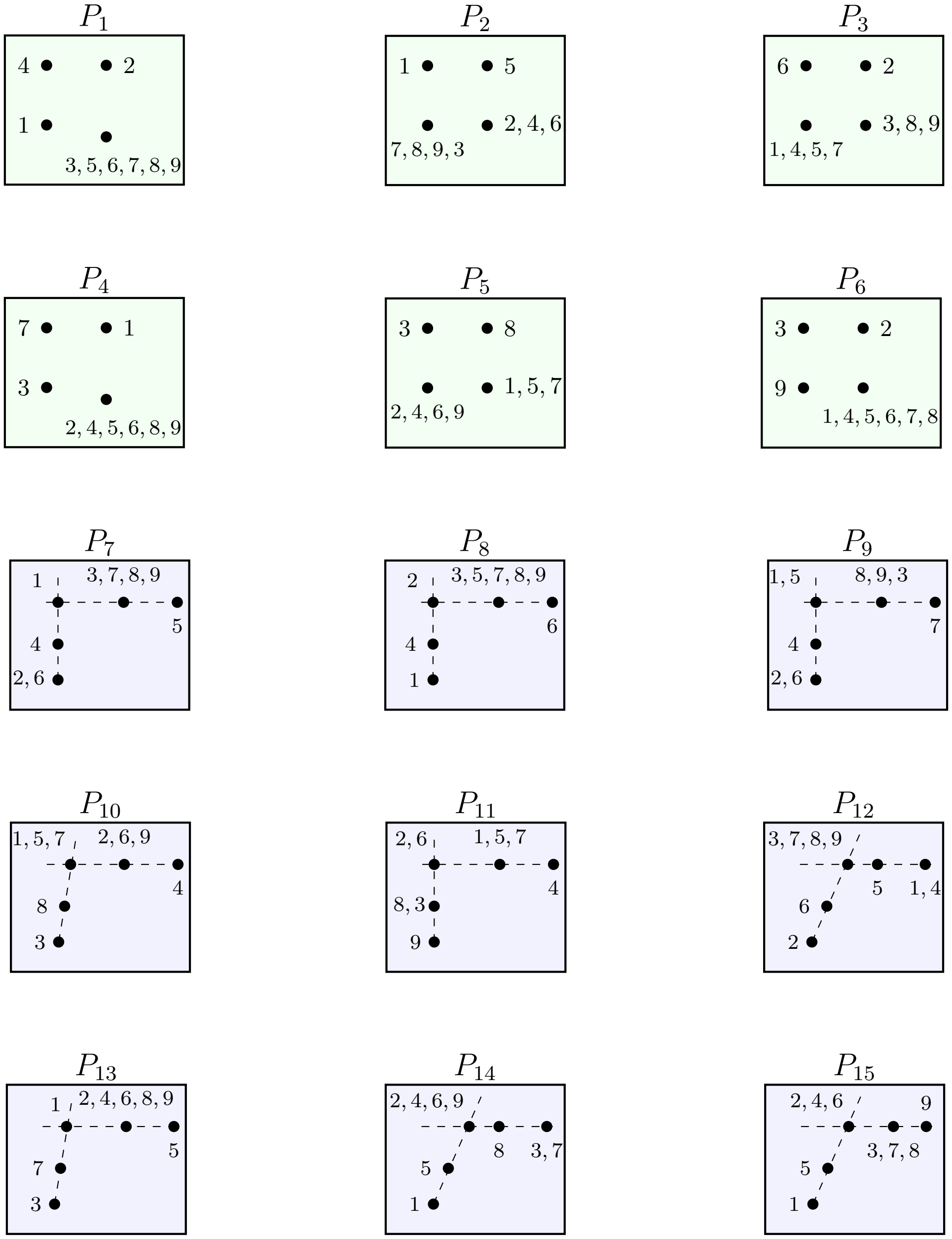
\begin{figure}[H]
	\centering
	
	\begin{minipage}[t]{0.3\textwidth}
		\centering
		\begin{tikzpicture}[scale=0.8]
		\draw[thick, fill=green!5] (0,0) rectangle (3,2.5);
		\node at (1.5,2.8) {$P_1$};

		\node[circle,fill, inner sep=1.5pt, label={[font=\scriptsize]left:$1$}] (A) at (0.7,1) {};
		
		\node[circle,fill, inner sep=1.5pt, label={[font=\scriptsize]right:$2$}] (A) at (1.7,2) {};
		
		\node[circle,fill, inner sep=1.5pt, label={[font=\scriptsize]left:$4$}] (A) at (0.7,2) {};
		
		\node[circle,fill, inner sep=1.5pt, label={[font=\tiny, xshift=6.5pt, label distance=0.6mm]below: $3,5,6,7,8,9$}] (A) at (1.7,0.8) {};
		
	\end{tikzpicture}
		
	\end{minipage}
	\hfill
	\begin{minipage}[t]{0.3\textwidth}
		\centering
		\begin{tikzpicture}[scale=0.8]
			\draw[thick, fill=green!5] (0,0) rectangle (3,2.5);
			\node at (1.5,2.8) {$P_2$};

			\node[circle,fill, inner sep=1.5pt, label={[font=\tiny]below:$7,8,9,3$}] (A) at (0.7,1) {};
			
			\node[circle,fill, inner sep=1.5pt, label={[font=\scriptsize]right:$5$}] (A) at (1.7,2) {};
			
			\node[circle,fill, inner sep=1.5pt, label={[font=\scriptsize]left:$1$}] (A) at (0.7,2) {};
			
			\node[circle,fill, inner sep=1.5pt, label={[font=\scriptsize]right:$2,4,6$}] (A) at (1.7,1) {};
			
		\end{tikzpicture}
		
	\end{minipage}
	\hfill
	\begin{minipage}[t]{0.3\textwidth}
		\centering
		\begin{tikzpicture}[scale=0.8]
			\draw[thick, fill=green!5] (0,0) rectangle (3,2.5);
			\node at (1.5,2.8) {$P_3$};
			
			\node[circle,fill, inner sep=1.5pt, label={[font=\tiny]below:$1,4,5,7$}] (A) at (0.7,1) {};
			
			\node[circle,fill, inner sep=1.5pt, label={[font=\scriptsize]right:$2$}] (A) at (1.7,2) {};
			
			\node[circle,fill, inner sep=1.5pt, label={[font=\scriptsize]left:$6$}] (A) at (0.7,2) {};
			
			\node[circle,fill, inner sep=1.5pt, label={[font=\scriptsize]right:$3,8,9$}] (A) at (1.7,1) {};

		\end{tikzpicture}
		
	\end{minipage}
	
\end{figure}


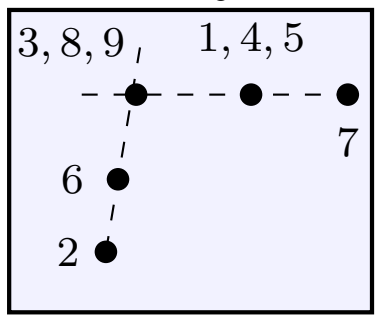
\begin{figure}[H]
	\centering
	
	\begin{minipage}[t]{0.3\textwidth}
		\centering
		\begin{tikzpicture}[scale=0.8]
			\draw[thick, fill=green!5] (0,0) rectangle (3,2.5);
			\node at (1.5,2.8) {$P_4$};

			\node[circle,fill, inner sep=1.5pt, label={[font=\scriptsize]left:$3$}] (A) at (0.7,1) {};
			
			\node[circle,fill, inner sep=1.5pt, label={[font=\scriptsize]right:$1$}] (A) at (1.7,2) {};
			
			\node[circle,fill, inner sep=1.5pt, label={[font=\scriptsize]left:$7$}] (A) at (0.7,2) {};
			
			\node[circle,fill, inner sep=1.5pt, label={[font=\tiny, xshift=6.5pt, label distance=0.6mm]below: $2,4,5,6,8,9$}] (A) at (1.7,0.8) {};
			
		\end{tikzpicture}
		
	\end{minipage}
	\hfill
	\begin{minipage}[t]{0.3\textwidth}
		\centering
		\begin{tikzpicture}[scale=0.8]
			\draw[thick, fill=green!5] (0,0) rectangle (3,2.5);
			\node at (1.5,2.8) {$P_5$};

			\node[circle,fill, inner sep=1.5pt, label={[font=\tiny]below:$2,4,6,9$}] (A) at (0.7,1) {};
			
			\node[circle,fill, inner sep=1.5pt, label={[font=\scriptsize]right:$8$}] (A) at (1.7,2) {};
			
			\node[circle,fill, inner sep=1.5pt, label={[font=\scriptsize]left:$3$}] (A) at (0.7,2) {};
			
			\node[circle,fill, inner sep=1.5pt, label={[font=\scriptsize]right:$1,5,7$}] (A) at (1.7,1) {};
			
		\end{tikzpicture}
		
	\end{minipage}
	\hfill
	\begin{minipage}[t]{0.3\textwidth}
		\centering
		\begin{tikzpicture}[scale=0.8]
			\draw[thick, fill=green!5] (0,0) rectangle (3,2.5);
			\node at (1.5,2.8) {$P_6$};
			
			\node[circle,fill, inner sep=1.5pt, label={[font=\scriptsize]left:$9$}] (A) at (0.7,1) {};
			
			\node[circle,fill, inner sep=1.5pt, label={[font=\scriptsize]right:$2$}] (A) at (1.7,2) {};
			
			\node[circle,fill, inner sep=1.5pt, label={[font=\scriptsize]left:$3$}] (A) at (0.7,2) {};
			
			\node[circle,fill, inner sep=1.5pt, label={[font=\tiny, xshift=6.5pt, label distance=0.6mm]below:$1,4,5,6,7,8$}] (A) at (1.7,1) {};

		\end{tikzpicture}
		
	\end{minipage}
	
\end{figure}


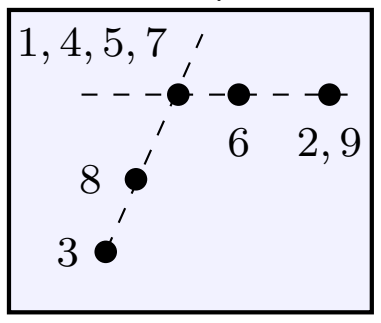
\begin{figure}[H]
	\centering
	
	\begin{minipage}[t]{0.3\textwidth}
		\centering
		\begin{tikzpicture}[scale=0.8]
			\draw[thick, fill=blue!5] (0,0) rectangle (3,2.5);
			\node at (1.5,2.8) {$P_7$};
			
			\node[circle,fill, inner sep=1.5pt, label={[font=\tiny,xshift=0.5mm]left:$2,6$}] (A) at (0.8,0.5) {};
			
			\node[circle,fill, inner sep=1.5pt, label={[font=\tiny]left:$4$}] (A) at (0.8,1.1) {};
			
			\node[circle,fill, inner sep=1.5pt, label={[font=\tiny]above left:$1$}] (A) at (0.8,1.8) {};

			\node[circle,fill, inner sep=1.5pt, label={[font=\tiny]above:$3,7,8,9$}] (A) at (1.9,1.8) {};

			\node[circle,fill, inner sep=1.5pt, label={[font=\tiny]below:$5$}] (A) at (2.8,1.8) {};

			\draw[dashed] (0.8,0.5) -- (0.8,2.3);

			\draw[dashed] (0.6,1.8) -- (2.8,1.8);

		\end{tikzpicture}
		
		
	\end{minipage}
	\hfill
	\begin{minipage}[t]{0.3\textwidth}
		\centering
		\begin{tikzpicture}[scale=0.8]
			\draw[thick, fill=blue!5] (0,0) rectangle (3,2.5);
		\node at (1.5,2.8) {$P_8$};
		
		\node[circle,fill, inner sep=1.5pt, label={[font=\tiny,xshift=0.5mm]left:$1$}] (A) at (0.8,0.5) {};
		
		\node[circle,fill, inner sep=1.5pt, label={[font=\tiny]left:$4$}] (A) at (0.8,1.1) {};
		
		\node[circle,fill, inner sep=1.5pt, label={[font=\tiny]above left:$2$}] (A) at (0.8,1.8) {};

		\node[circle,fill, inner sep=1.5pt, label={[font=\tiny]above:$3,5,7,8,9$}] (A) at (1.9,1.8) {};

		\node[circle,fill, inner sep=1.5pt, label={[font=\tiny]below:$6$}] (A) at (2.8,1.8) {};

		\draw[dashed] (0.8,0.5) -- (0.8,2.3);

		\draw[dashed] (0.6,1.8) -- (2.8,1.8);

		\end{tikzpicture}
		
	\end{minipage}
	\hfill
	\begin{minipage}[t]{0.3\textwidth}
		\centering
		\begin{tikzpicture}[scale=0.8]
				\draw[thick, fill=blue!5] (0,0) rectangle (3,2.5);
			\node at (1.5,2.8) {$P_9$};
			
			\node[circle,fill, inner sep=1.5pt, label={[font=\tiny,xshift=0.5mm]left:$2,6$}] (A) at (0.8,0.5) {};
			
			\node[circle,fill, inner sep=1.5pt, label={[font=\tiny]left:$4$}] (A) at (0.8,1.1) {};
			
			\node[circle,fill, inner sep=1.5pt, label={[font=\tiny]above left:$1,5$}] (A) at (0.8,1.8) {};

			\node[circle,fill, inner sep=1.5pt, label={[font=\tiny]above:$8,9,3$}] (A) at (1.9,1.8) {};

			\node[circle,fill, inner sep=1.5pt, label={[font=\tiny]below:$7$}] (A) at (2.8,1.8) {};

			\draw[dashed] (0.8,0.5) -- (0.8,2.3);

			\draw[dashed] (0.6,1.8) -- (2.8,1.8);

		\end{tikzpicture}
		
	\end{minipage}
	
\end{figure}


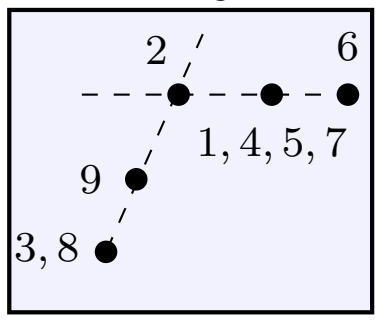
\begin{figure}[H]
	\centering
	
	\begin{minipage}[t]{0.3\textwidth}
		\centering
		\begin{tikzpicture}[scale=0.8]
			\draw[thick, fill=blue!5] (0,0) rectangle (3,2.5);
			\node at (1.5,2.8) {$P_{10}$};
			
			\node[circle,fill, inner sep=1.5pt, label={[font=\tiny,xshift=0.5mm]left:$3$}] (A) at (0.8,0.5) {};
			
			\node[circle,fill, inner sep=1.5pt, label={[font=\tiny]left:$8$}] (A) at (0.9,1.1) {};
			
			\node[circle,fill, inner sep=1.5pt, label={[font=\tiny,xshift=1.3mm]above left:$1,5,7$}] (A) at (1,1.8) {};

			\node[circle,fill, inner sep=1.5pt, label={[font=\tiny]above:$2,6,9$}] (A) at (1.9,1.8) {};

			\node[circle,fill, inner sep=1.5pt, label={[font=\tiny]below:$4$}] (A) at (2.8,1.8) {};

			\draw[dashed] (0.8,0.5) -- (1.1,2.3);

			\draw[dashed] (0.6,1.8) -- (2.8,1.8);

		\end{tikzpicture}
		
		
	\end{minipage}
	\hfill
	\begin{minipage}[t]{0.3\textwidth}
		\centering
		\begin{tikzpicture}[scale=0.8]
			\draw[thick, fill=blue!5] (0,0) rectangle (3,2.5);
			\node at (1.5,2.8) {$P_{11}$};
			
			\node[circle,fill, inner sep=1.5pt, label={[font=\tiny,xshift=0.5mm]left:$9$}] (A) at (0.8,0.5) {};
			
			\node[circle,fill, inner sep=1.5pt, label={[font=\tiny,xshift=1.1mm]left:$8,3$}] (A) at (0.8,1.1) {};
			
			\node[circle,fill, inner sep=1.5pt, label={[font=\tiny,xshift=1.1mm]above left:$2,6$}] (A) at (0.8,1.8) {};

			\node[circle,fill, inner sep=1.5pt, label={[font=\tiny]above:$1,5,7$}] (A) at (1.9,1.8) {};

			\node[circle,fill, inner sep=1.5pt, label={[font=\tiny]below:$4$}] (A) at (2.8,1.8) {};

			\draw[dashed] (0.8,0.5) -- (0.8,2.3);

			\draw[dashed] (0.6,1.8) -- (2.8,1.8);

		\end{tikzpicture}
		
	\end{minipage}
	\hfill
	\begin{minipage}[t]{0.3\textwidth}
		\centering
		\begin{tikzpicture}[scale=0.8]
			\draw[thick, fill=blue!5] (0,0) rectangle (3,2.5);
		\node at (1.5,2.8) {$P_{12}$};
		
		\node[circle,fill, inner sep=1.5pt, label={[font=\tiny,xshift=0.5mm]left:$2$}] (A) at (0.8,0.5) {};
		
		\node[circle,fill, inner sep=1.5pt, label={[font=\tiny]left:$6$}] (A) at (1.05,1.1) {};
		
		\node[circle,fill, inner sep=1.5pt, label={[font=\tiny,xshift=1.3mm]above left:$3,7,8,9$}] (A) at (1.4,1.8) {};

		\node[circle,fill, inner sep=1.5pt, label={[font=\tiny]below:$5$}] (A) at (1.9,1.8) {};

		\node[circle,fill, inner sep=1.5pt, label={[font=\tiny]below:$1,4$}] (A) at (2.7,1.8) {};

		\draw[dashed] (0.8,0.5) -- (1.6,2.3);

		\draw[dashed] (0.6,1.8) -- (2.8,1.8);

		\end{tikzpicture}
		
	\end{minipage}
	
\end{figure}


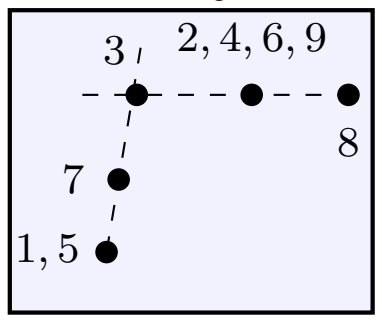
\begin{figure}[H]
	\centering
	
	\begin{minipage}[t]{0.3\textwidth}
		\centering
		\begin{tikzpicture}[scale=0.8]
			\draw[thick, fill=blue!5] (0,0) rectangle (3,2.5);
			\node at (1.5,2.8) {$P_{13}$};
			
			\node[circle,fill, inner sep=1.5pt, label={[font=\tiny,xshift=0.5mm]left:$3$}] (A) at (0.8,0.5) {};
			
			\node[circle,fill, inner sep=1.5pt, label={[font=\tiny]left:$7$}] (A) at (0.9,1.1) {};
			
			\node[circle,fill, inner sep=1.5pt, label={[font=\tiny,xshift=1.3mm]above left:$1$}] (A) at (1,1.8) {};

			\node[circle,fill, inner sep=1.5pt, label={[font=\tiny,label distance=0.1mm]above:$2,4,6,8,9$}] (A) at (2,1.8) {};

			\node[circle,fill, inner sep=1.5pt, label={[font=\tiny]below:$5$}] (A) at (2.8,1.8) {};

			\draw[dashed] (0.8,0.5) -- (1.1,2.3);

			\draw[dashed] (0.6,1.8) -- (2.8,1.8);

		\end{tikzpicture}
		
		
	\end{minipage}
	\hfill
	\begin{minipage}[t]{0.3\textwidth}
		\centering
		\begin{tikzpicture}[scale=0.8]
			\draw[thick, fill=blue!5] (0,0) rectangle (3,2.5);
		\node at (1.5,2.8) {$P_{14}$};
		
		\node[circle,fill, inner sep=1.5pt, label={[font=\tiny,xshift=0.5mm]left:$1$}] (A) at (0.8,0.5) {};
		
		\node[circle,fill, inner sep=1.5pt, label={[font=\tiny]left:$5$}] (A) at (1.05,1.1) {};
		
		\node[circle,fill, inner sep=1.5pt, label={[font=\tiny,xshift=1.3mm]above left:$2,4,6,9$}] (A) at (1.4,1.8) {};

		\node[circle,fill, inner sep=1.5pt, label={[font=\tiny]below:$8$}] (A) at (1.9,1.8) {};

		\node[circle,fill, inner sep=1.5pt, label={[font=\tiny]below:$3,7$}] (A) at (2.7,1.8) {};

		\draw[dashed] (0.8,0.5) -- (1.6,2.3);

		\draw[dashed] (0.6,1.8) -- (2.8,1.8);
		
		\end{tikzpicture}
		
	\end{minipage}
	\hfill
	\begin{minipage}[t]{0.3\textwidth}
		\centering
		\begin{tikzpicture}[scale=0.8]
			\draw[thick, fill=blue!5] (0,0) rectangle (3,2.5);
			\node at (1.5,2.8) {$P_{15}$};
			
			\node[circle,fill, inner sep=1.5pt, label={[font=\tiny,xshift=0.5mm]left:$1$}] (A) at (0.8,0.5) {};
			
			\node[circle,fill, inner sep=1.5pt, label={[font=\tiny]left:$5$}] (A) at (1.05,1.1) {};
			
			\node[circle,fill, inner sep=1.5pt, label={[font=\tiny,xshift=1.3mm]above left:$2,4,6$}] (A) at (1.4,1.8) {};

			\node[circle,fill, inner sep=1.5pt, label={[font=\tiny]below:$3,7,8$}] (A) at (2.15,1.8) {};

			\node[circle,fill, inner sep=1.5pt, label={[font=\tiny]above:$9$}] (A) at (2.7,1.8) {};

			\draw[dashed] (0.8,0.5) -- (1.6,2.3);

			\draw[dashed] (0.6,1.8) -- (2.8,1.8);

		\end{tikzpicture}
		
	\end{minipage}
	
\end{figure}


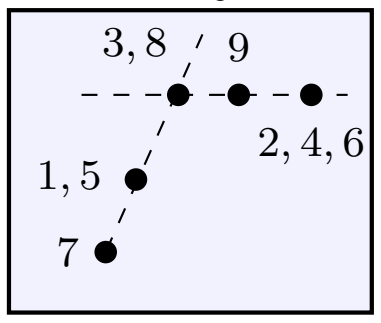
\begin{figure}[H]
	\centering
	
	\begin{minipage}[t]{0.3\textwidth}
		\centering
		\begin{tikzpicture}[scale=0.8]
			\draw[thick, fill=blue!5] (0,0) rectangle (3,2.5);
			\node at (1.5,2.8) {$P_{16}$};
			
			\node[circle,fill, inner sep=1.5pt, label={[font=\tiny,xshift=0.5mm]left:$2$}] (A) at (0.8,0.5) {};
			
			\node[circle,fill, inner sep=1.5pt, label={[font=\tiny]left:$6$}] (A) at (0.9,1.1) {};
			
			\node[circle,fill, inner sep=1.5pt, label={[font=\tiny,xshift=1.3mm]above left:$3,8,9$}] (A) at (1.05,1.8) {};

			\node[circle,fill, inner sep=1.5pt, label={[font=\tiny,label distance=0.1mm]above:$1,4,5$}] (A) at (2,1.8) {};

			\node[circle,fill, inner sep=1.5pt, label={[font=\tiny]below:$7$}] (A) at (2.8,1.8) {};

			\draw[dashed] (0.8,0.5) -- (1.1,2.3);

			\draw[dashed] (0.6,1.8) -- (2.8,1.8);

		\end{tikzpicture}
		
		
	\end{minipage}
	\hfill
	\begin{minipage}[t]{0.3\textwidth}
		\centering
		\begin{tikzpicture}[scale=0.8]
			\draw[thick, fill=blue!5] (0,0) rectangle (3,2.5);
			\node at (1.5,2.8) {$P_{17}$};
			
			\node[circle,fill, inner sep=1.5pt, label={[font=\tiny,xshift=0.5mm]left:$3$}] (A) at (0.8,0.5) {};
			
			\node[circle,fill, inner sep=1.5pt, label={[font=\tiny]left:$8$}] (A) at (1.05,1.1) {};
			
			\node[circle,fill, inner sep=1.5pt, label={[font=\tiny,xshift=1.3mm]above left:$1,4,5,7$}] (A) at (1.4,1.8) {};

			\node[circle,fill, inner sep=1.5pt, label={[font=\tiny]below:$6$}] (A) at (1.9,1.8) {};

			\node[circle,fill, inner sep=1.5pt, label={[font=\tiny]below:$2,9$}] (A) at (2.65,1.8) {};

			\draw[dashed] (0.8,0.5) -- (1.6,2.3);

			\draw[dashed] (0.6,1.8) -- (2.8,1.8);
			
		\end{tikzpicture}
		
	\end{minipage}
	\hfill
	\begin{minipage}[t]{0.3\textwidth}
		\centering
		\begin{tikzpicture}[scale=0.8]
			\draw[thick, fill=blue!5] (0,0) rectangle (3,2.5);
			\node at (1.5,2.8) {$P_{18}$};
			
			\node[circle,fill, inner sep=1.5pt, label={[font=\tiny,xshift=0.5mm]left:$3,8$}] (A) at (0.8,0.5) {};
			
			\node[circle,fill, inner sep=1.5pt, label={[font=\tiny]left:$9$}] (A) at (1.05,1.1) {};
			
			\node[circle,fill, inner sep=1.5pt, label={[font=\tiny,xshift=1.3mm]above left:$2$}] (A) at (1.4,1.8) {};

			\node[circle,fill, inner sep=1.5pt, label={[font=\tiny]below:$1,4,5,7$}] (A) at (2.17,1.8) {};

			\node[circle,fill, inner sep=1.5pt, label={[font=\tiny]above:$6$}] (A) at (2.8,1.8) {};

			\draw[dashed] (0.8,0.5) -- (1.6,2.3);

			\draw[dashed] (0.6,1.8) -- (2.8,1.8);

		\end{tikzpicture}
		
	\end{minipage}
	
\end{figure}


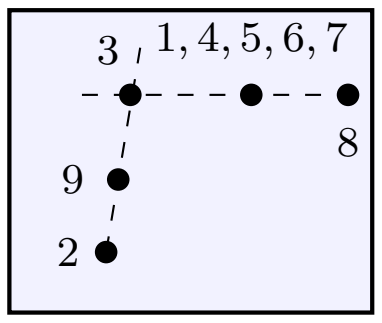
\begin{figure}[H]
	\centering
	
	\begin{minipage}[t]{0.3\textwidth}
		\centering
		\begin{tikzpicture}[scale=0.8]
			\draw[thick, fill=blue!5] (0,0) rectangle (3,2.5);
			\node at (1.5,2.8) {$P_{19}$};
			
			\node[circle,fill, inner sep=1.5pt, label={[font=\tiny,xshift=0.5mm]left:$1,5$}] (A) at (0.8,0.5) {};
			
			\node[circle,fill, inner sep=1.5pt, label={[font=\tiny]left:$7$}] (A) at (0.9,1.1) {};
			
			\node[circle,fill, inner sep=1.5pt, label={[font=\tiny,xshift=1.3mm]above left:$3$}] (A) at (1.05,1.8) {};

			\node[circle,fill, inner sep=1.5pt, label={[font=\tiny,label distance=0.1mm]above:$2,4,6,9$}] (A) at (2,1.8) {};

			\node[circle,fill, inner sep=1.5pt, label={[font=\tiny]below:$8$}] (A) at (2.8,1.8) {};

			\draw[dashed] (0.8,0.5) -- (1.1,2.3);

			\draw[dashed] (0.6,1.8) -- (2.8,1.8);

		\end{tikzpicture}
		
		
	\end{minipage}
	\hfill
	\begin{minipage}[t]{0.3\textwidth}
		\centering
		\begin{tikzpicture}[scale=0.8]
			\draw[thick, fill=blue!5] (0,0) rectangle (3,2.5);
			\node at (1.5,2.8) {$P_{20}$};
			
			\node[circle,fill, inner sep=1.5pt, label={[font=\tiny,xshift=0.5mm]left:$7$}] (A) at (0.8,0.5) {};
			
			\node[circle,fill, inner sep=1.5pt, label={[font=\tiny]left:$1,5$}] (A) at (1.05,1.1) {};
			
			\node[circle,fill, inner sep=1.5pt, label={[font=\tiny,xshift=1.3mm]above left:$3,8$}] (A) at (1.4,1.8) {};

			\node[circle,fill, inner sep=1.5pt, label={[font=\tiny]above:$9$}] (A) at (1.9,1.8) {};

			\node[circle,fill, inner sep=1.5pt, label={[font=\tiny]below:$2,4,6$}] (A) at (2.5,1.8) {};

			\draw[dashed] (0.8,0.5) -- (1.6,2.3);

			\draw[dashed] (0.6,1.8) -- (2.8,1.8);
			
		\end{tikzpicture}
		
	\end{minipage}
	\hfill
	\begin{minipage}[t]{0.3\textwidth}
		\centering
		\begin{tikzpicture}[scale=0.8]
			\draw[thick, fill=blue!5] (0,0) rectangle (3,2.5);
		\node at (1.5,2.8) {$P_{21}$};
		
		\node[circle,fill, inner sep=1.5pt, label={[font=\tiny,xshift=0.5mm]left:$2$}] (A) at (0.8,0.5) {};
		
		\node[circle,fill, inner sep=1.5pt, label={[font=\tiny]left:$9$}] (A) at (0.9,1.1) {};
		
		\node[circle,fill, inner sep=1.5pt, label={[font=\tiny,xshift=1.3mm]above left:$3$}] (A) at (1,1.8) {};

		\node[circle,fill, inner sep=1.5pt, label={[font=\tiny,label distance=0.1mm]above:$1,4,5,6,7$}] (A) at (2,1.8) {};

		\node[circle,fill, inner sep=1.5pt, label={[font=\tiny]below:$8$}] (A) at (2.8,1.8) {};

		\draw[dashed] (0.8,0.5) -- (1.1,2.3);

		\draw[dashed] (0.6,1.8) -- (2.8,1.8);

		\end{tikzpicture}
		
	\end{minipage}
	
\end{figure}

One can also achieve these linear matroids starting from a non-regular decomposition of $6.\Delta_2$ and then by using Cayley trick \cite[Theorem 1.4]{cayley} reach a decomposition of $\Delta_2\times \Delta_5$ and finally 
a decomposition for $\Delta(3,9)$\cite[Theorem 3.3]{oriented}.
 This  
non-regular matroid decomposition determines a tuple $(P_i)_{i=1}^{21} $ such that every pair of them separated by a single wall, satisfies the compatibility condition by theorem \ref{theo4}. 
  On the other side, it is clear from the structures of these point configurations that the contraction always has at most three different points. Thus remark
  \ref{gooood} part (2), 
 implies that any pair among them separated by a single wall, is compatible as a point of the inverse limit 
 $M(3,9)$. Now  lemma   \ref{compone} says $(P_i)_{i=1}^{21} $   is a point of the inverse limit
  $M(3,9)$.
 
If the map $f$ is an isomorphism, then every matroid decomposition of $\Delta(3,9)$ should be regular which is a contradiction. By the lemma below,  	$X(3,9)$ and 	$M(3,9)$ are not isomorphic.

\begin{lemma}
	If $f:X\to Z$ is a closed embedding between algebraic varieties which is not an isomorphism
	and $X$ is an irreducible variety, then $X$ and $Z$ are not isomorphic.
\end{lemma}

\begin{proof}
	Assume that $X$ and $Z$ are isomorphic and  $g:Z\to X$ is the isomorphism. Now consider the map $h=g\circ f: X\to X$. Since $f$ is a closed embedding and $g$ an isomorphism, $h$ is also a closed embedding. But $\dim(h(X))=\dim(X)$ and since $X$ is irreducible thus $h(X)=X$. Therefore, $h$ is a bijective closed embedding which is an isomorphism. In this way, we prove that $f=g^{-1}\circ h$ should also be an isomorphism, which is a contradiction.
\end{proof}

If $m=2$, the isomorphism between  $M(2,t)$ and $X(2,t)$ is known,  see for example \cite{Kap1} or \cite{BH}. If $m=3$ , $t=5$, we claim that the morphism 
$X(3,5)\longrightarrow M(3,5)$
is bijective. By table 4.2 in \cite{Alex} all matroid decompositions of $\Delta(3,5)$ are in three forms and each of them is representative of some point configurations:

(A) If the points are in  a general position, then  the decomposition  is just $\Delta(3,5)$ and  they are such as the picture below:

\begin{figure}[h]
	\centering
	
	\begin{minipage}[t]{0.45\textwidth}
		\centering
		\begin{tikzpicture}[scale=0.9]
			\draw[thick, fill=yellow!5] (0,0) rectangle (4,3);
			\node at (2,3.3) {$P_1$};
			\node[circle,fill, inner sep=2pt, label={left:$1$}] (A) at (1.5,0.5) {};
			
			\node[circle,fill, inner sep=2pt, label={left:$2$}] (B) at (0.7,1.7) {};

			\node[circle,fill, inner sep=2pt, label={left:$3$}] (C) at (2,2.4) {};
			
			\node[circle,fill, inner sep=2pt, label={right:$4$}] (D) at (3,2) {};
			
			\node[circle,fill, inner sep=2pt, label={below:$5$}] (E) at (3.5,0.7) {};

		\end{tikzpicture}
		
		\vspace{0.3cm}
		
	\end{minipage}
\end{figure}

This morphism is identity on this part.

(B)	If the decomposition  is
\begin{center}
	
	$\left\{\theta\in\Delta(3,5):\theta_{1,2,3}\leq 2\right\}\cup \left\{\theta\in\Delta(3,5):\theta_{4,5}\leq 1\right\}$
\end{center} 
then the point configurations would be such as shown in the picture below:
\begin{figure}[h]
	\centering
	
	\begin{minipage}[t]{0.45\textwidth}
		\centering
		\begin{tikzpicture}[scale=0.9]
			\draw[thick, fill=orange!5] (0,0) rectangle (4,3);
			\node at (2,3.3) {$P_1$};
			\node[circle,fill, inner sep=2pt, label={left:$1$}] (A) at (1,1) {};
			
			\node[circle,fill, inner sep=2pt, label={left:$2$}] (B) at (1,1.7) {};

			\node[circle,fill, inner sep=2pt, label={left:$3$}] (C) at (1,2.4) {};
			
			\node[circle,fill, inner sep=2pt, label={right:$4$}] (D) at (3,2) {};
			
			\node[circle,fill, inner sep=2pt, label={below:$5$}] (E) at (3.5,1.3) {};

			\draw[dashed] (1,0.6) -- (1,2.9); 
		\end{tikzpicture}
		
		\vspace{0.3cm}
		$\displaystyle \theta_{1,2,3}\leq 2$
	\end{minipage}
	\hfill
	\begin{minipage}[t]{0.45\textwidth}
		\centering
		\begin{tikzpicture}[scale=0.9]
			\draw[thick, fill=green!5] (0,0) rectangle (4,3);
			\node at (2,3.3) {$P_2$};

			\node[circle,fill, inner sep=2pt, label={left:$1$}] (A) at (1.5,1) {};
			
			\node[circle,fill, inner sep=2pt, label={left:$2$}] (A) at (1.5,2) {};
			\node[circle,fill, inner sep=2pt, label={right:$3$}] (A) at (2.5,2) {};
			\node[circle,fill, inner sep=2pt, label={right:$4,5$}] (A) at (2.5,1) {};

		\end{tikzpicture}
		
		\vspace{0.3cm}
		$\theta_{4,5}\leq 1$
	\end{minipage}
	
\end{figure}

(C)	If the decomposition  is
\begin{center}
	
	$\left\{\theta\in\Delta(3,5):\theta_{1,2,5}\leq 2,\theta_{3,4,5}\leq 2\right\}\cup \left\{\theta\in\Delta(3,5):\theta_{3,4}\leq 1\right\}\cup \left\{\theta\in\Delta(3,5):\theta_{1,2}\leq 1\right\}$
\end{center}

then the point configurations would be such as shown in the  picture below:

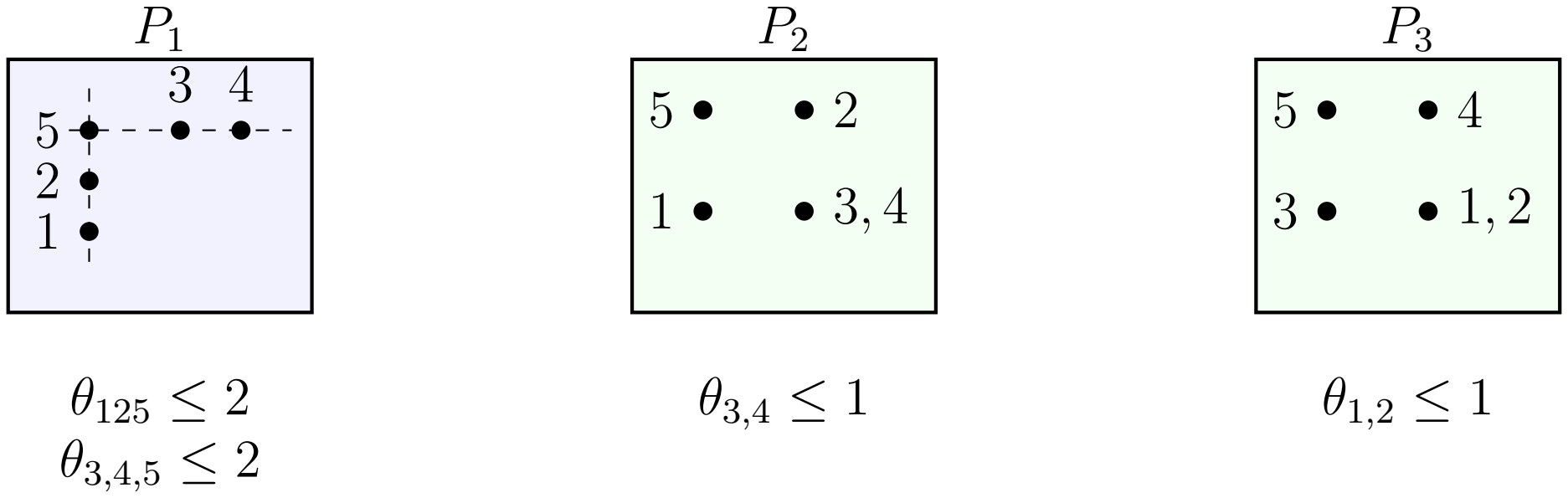
\begin{figure}[H]
	\centering
	
	\begin{minipage}[t]{0.32\textwidth}
		\centering
		\begin{tikzpicture}[scale=0.8]
			\draw[thick, fill=blue!5] (0,0) rectangle (3,2.5);
			\node at (1.5,2.8) {$P_1$};
			
			\node[circle,fill, inner sep=1.5pt, label={left:$1$}] (A) at (0.8,0.8) {};
			
			\node[circle,fill, inner sep=1.5pt, label={left:$2$}] (A) at (0.8,1.3) {};
			
			\node[circle,fill, inner sep=1.5pt, label={left:$5$}] (A) at (0.8,1.8) {};

			\node[circle,fill, inner sep=1.5pt, label={above:$3$}] (A) at (1.7,1.8) {};

			\node[circle,fill, inner sep=1.5pt, label={above:$4$}] (A) at (2.3,1.8) {};

			\draw[dashed] (0.8,0.5) -- (0.8,2.3);

			\draw[dashed] (0.6,1.8) -- (2.8,1.8);

		\end{tikzpicture}
		
		\vspace{0.3cm}
		$\theta_{125}\leq 2$ 
		
		$\theta_{3,4,5}\leq 2$
	\end{minipage}
	\hfill
	\begin{minipage}[t]{0.32\textwidth}
		\centering
		\begin{tikzpicture}[scale=0.8]
			\draw[thick, fill=green!5] (0,0) rectangle (3,2.5);
			\node at (1.5,2.8) {$P_2$};

			\node[circle,fill, inner sep=1.5pt, label={left:$1$}] (A) at (0.7,1) {};
			
			\node[circle,fill, inner sep=1.5pt, label={right:$2$}] (A) at (1.7,2) {};
			
			\node[circle,fill, inner sep=1.5pt, label={left:$5$}] (A) at (0.7,2) {};
			
			\node[circle,fill, inner sep=1.5pt, label={right:$3,4$}] (A) at (1.7,1) {};
			
		\end{tikzpicture}
		
		\vspace{0.3cm}
		$\theta_{3,4}\leq 1$
	\end{minipage}
	\hfill
	\begin{minipage}[t]{0.32\textwidth}
		\centering
		\begin{tikzpicture}[scale=0.8]
			\draw[thick, fill=green!5] (0,0) rectangle (3,2.5);
			\node at (1.5,2.8) {$P_3$};
			
			\node[circle,fill, inner sep=1.5pt, label={left:$3$}] (A) at (0.7,1) {};
			
			\node[circle,fill, inner sep=1.5pt, label={right:$4$}] (A) at (1.7,2) {};
			
			\node[circle,fill, inner sep=1.5pt, label={left:$5$}] (A) at (0.7,2) {};
			
			\node[circle,fill, inner sep=1.5pt, label={right:$1,2$}] (A) at (1.7,1) {};

		\end{tikzpicture}
		
		\vspace{0.3cm}
		$\theta_{1,2}\leq 1$
	\end{minipage}
	
\end{figure}

If we put $Z_i=\overline{PGL(m).P_i}$ it would be easy to see  the behavior of the map in each case:
in the first case (A) the cycle ($Z_1$) is sent to $P_1$, in the second case (B) the cycle $Z_1+Z_2$ is sent to the tuple $(P_1,P_2)$ and in the last case (C) the cycle  $Z_1+Z_2+Z_3$ is sent to the tuple $(P_1,P_2,P_3)$. 	In fact, each point of 
$M(3,5)$ is in one of these forms,
and clearly this morphism is surjective and injective.
Thus $f$ is a closed embedding  by Theorem \ref{theo7} which is a bijective map and so an isomorphism.

\vspace{1cm}

{\bf Acknowledgement.} We would like to thank everyone who helped us during this work. The first author made connections via email with some experts and asked them about the relationship between the inverse limit and Chow quotient. They kindly answered including Valery Alexeev, Mikhail Kapranov,   Jenia Tevelev, Luca Schaffler and Nolan Schock. Valery Alexeev informed us that points of inverse limit should be face-fitting and helped us a lot in learning his beautiful book \cite{Alex}. Mikhail Kapranov also let us know that the converse of his Theorem \ref{theo6} is not always true which was a significant help during our research as well as lots of useful discussion about his interesting papers \cite{Kap1,kap2}. We also want to thank Ali Partofard, Seyed Ali Akbar Hosseini, Hesam Rajabzadeh and Hassan Norouzi for many useful discussions.

\label{References}

\renewcommand\bibname{referenceprevised}
\bibliographystyle{IEEEtran} 

\bibliography{referenceprevised}

\end{document}